\documentclass[11pt,a4paper]{amsart}
\usepackage[T1]{fontenc}
\usepackage[utf8]{inputenc}
\usepackage{lmodern,microtype,mathtools,amssymb,enumitem}

\usepackage[left=2cm, right=2cm, top=2cm, bottom=2cm]{geometry}

\usepackage{xcolor}
\usepackage[numbers, sort&compress]{natbib}
\usepackage[colorlinks=true,linkcolor=blue,citecolor=blue,urlcolor=blue]{hyperref}

\usepackage{todonotes}
\setuptodonotes{
  bordercolor=orange,
  textcolor=black,
  linecolor=orange,
  inline,
  figwidth=\linewidth
}

\hypersetup{pdftitle={A Nehari--Pankov manifold approach to ground states of curl--curl problems with sign-changing nonlinearities},pdfauthor={Bartosz Bieganowski}}

\numberwithin{equation}{section}
\newtheorem{theorem}{Theorem}[section]
\newtheorem{proposition}[theorem]{Proposition}
\newtheorem{lemma}[theorem]{Lemma}

\theoremstyle{definition}

\newtheorem{remark}[theorem]{Remark}
\newtheorem{example}[theorem]{Example}

\newcommand{\R}{\mathbb R}
\newcommand{\curl}{\nabla\times}
\newcommand{\V}{\mathcal V}
\newcommand{\W}{\mathcal W}
\newcommand{\N}{\mathcal N}
\newcommand{\M}{\mathcal M}
\newcommand{\PP}{\mathcal P}
\newcommand{\GG}{\mathcal G}
\newcommand{\RR}{\mathcal R}
\newcommand{\JJ}{\mathcal J}
\newcommand{\II}{\mathcal I}
\newcommand{\T}{\mathcal T}
\newcommand{\ff}{\mathbf f}
\newcommand{\dx}{\,dx}
\newcommand{\weak}{\rightharpoonup}
\newcommand{\tX}{\widetilde X}
\DeclareMathOperator{\diam}{diam}
\DeclareMathOperator{\dv}{div}
\let\originalleft\left
\let\originalright\right
\renewcommand{\left}{\mathopen{}\mathclose\bgroup\originalleft}
\renewcommand{\right}{\aftergroup\egroup\originalright}
\allowdisplaybreaks[2]

\title[Ground states of curl--curl problems with sign-changing nonlinearities]{A Nehari--Pankov manifold approach to ground states of curl--curl problems with sign-changing nonlinearities}
\author[B. Bieganowski]{Bartosz Bieganowski}
\address[B. Bieganowski]{\newline\indent
	Faculty of Mathematics, Informatics and Mechanics, \newline\indent
	University of Warsaw, \newline\indent
	ul. Banacha 2, 02-097 Warsaw, Poland}
\email{\href{mailto:bartoszb@mimuw.edu.pl}{bartoszb@mimuw.edu.pl}}

\date{\today}

\begin{document}
\begin{abstract}
We consider the problem
\[
\begin{cases}
\nabla\times\left(\mu(x)^{-1}\nabla\times u\right)-V(x)u
=f(x,|u|)\frac{u}{|u|}-\lambda\beta(x)|u|^{q-2}u \ \text{ in }\Omega,\\
 \nu\times u=0\ \text{ on }\partial\Omega,
\end{cases}
\]
in a bounded Lipschitz domain $\Omega\subset\R^3$\ {with exterior unit
normal $\nu$}, where {$\mu$, $V$ are symmetric, uniformly positive
definite matrix-valued coefficients, $\beta$ is bounded and bounded away
from zero,} $f(x,s)$ grows
like $s^{p-1}$, $2<q<p<6$ and $\lambda>0$. The primitive of the
right-hand side is negative for small $|u|$ and positive for large
$|u|$. We show that for small $\lambda>0$ the problem has a ground state and infinitely many solutions,
also in the resonant case, i.e.\ when $1$ is an eigenvalue of
$\nabla\times(\mu^{-1}\nabla\times\,\cdot\,)$ with weight $V$. For the
quasilinear problem with the additional term
$\tau\nabla\times(|\nabla\times u|^{r-2}\nabla\times u)$, $\tau>0$,
$1<r<2$, we obtain a ground state and infinitely many solutions for all sufficiently small $\lambda\ge0$, provided
that the first positive eigenvalue of this weighted problem is not
smaller than $1$; if $\Omega$ is convex, this holds whenever
$\|\mu\|_{L^\infty}\|V\|_{L^\infty}(\diam\Omega)^2\le\pi^2$. The proofs
are based on a variant of the Nehari--Pankov critical point theorem of
Bartsch and Mederski for functionals $J(u)=\frac12\|u^+\|^2-I(u)$ on
$X=X^+\oplus\widetilde X$, in which $I$ is required to be nonnegative
only on $\widetilde X$.
\end{abstract}
\maketitle

\section{Introduction}

Let $\Omega\subset\R^3$ be a bounded Lipschitz domain with exterior unit
normal $\nu$. We look for solutions $u\colon\Omega\to\R^3$ of
\begin{equation}\label{eq:Maxwell}
\begin{cases}
 \curl\left(\mu(x)^{-1}\curl u\right)-V(x)u=h_\lambda(x,u)
       &\text{in }\Omega,\\
 \nu\times u=0&\text{on }\partial\Omega,
\end{cases}
\end{equation}
and of the quasilinear problem
\begin{equation}\label{eq:magnetic}
\begin{cases}
 \curl\left(\mu(x)^{-1}\curl u+\tau|\curl u|^{r-2}\curl u\right)-V(x)u
       =h_\lambda(x,u) &\text{in }\Omega,\\
 \nu\times u=0 &\text{on }\partial\Omega,
\end{cases}
\end{equation}
where $\tau>0$, $1<r<2$, $\lambda\ge0$ and
\begin{equation}\label{eq:h}
 h_\lambda(x,u)=f(x,|u|)\frac{u}{|u|}-\lambda\beta(x)|u|^{q-2}u,
 \qquad h_\lambda(x,0)=0 .
\end{equation}
Here $\mu,V\in L^\infty(\Omega,\R^{3\times3})$ are matrix-valued
coefficients, $f\colon\Omega\times\R\to\R$ and $\beta\colon\Omega\to\R$
are given functions and $q>2$; see \ref{L1}, \ref{L2} and
\ref{R1}--\ref{R3} below for the precise assumptions.
The model case is
\[
 h_\lambda(x,u)=\alpha(x)|u|^{p-2}u-\lambda\beta(x)|u|^{q-2}u,
 \qquad 2<q<p<6,
\]
with $\alpha,\beta\in L^\infty(\Omega)$ bounded away from zero.
The
corresponding primitive $\frac{\alpha(x)}{p}|u|^p-\frac{\lambda\beta(x)}{q}|u|^q$
is negative for small $|u|$ and positive for large $|u|$ if $\lambda>0$.

Problem \eqref{eq:Maxwell} describes time-harmonic electromagnetic waves
in a nonlinear medium $\Omega$ surrounded by a perfect conductor. 
Let $\mathcal E$, $\mathcal H$ denote the electric and magnetic fields,
$\mathcal P$ the nonlinear polarization, ${\varepsilon_{\mathrm{el}}}$ the (linear)
permittivity and $\mu$ the permeability tensor. If the electric
displacement and the magnetic induction are given by
$\mathcal D={\varepsilon_{\mathrm{el}}(x)}\mathcal E+\mathcal P$ and
$\mathcal B={\mu(x)}\mathcal H$, then
Maxwell's equations in the absence of charges and currents yield
\[
 \curl({\mu(x)^{-1}}\curl\mathcal E)+{\varepsilon_{\mathrm{el}}(x)}\,\partial_t^2\mathcal E
 =-\partial_t^2\mathcal P ,
\]
and for $\mathcal E(t,x)=\operatorname{Re}(E(x)e^{i\omega t})$\ {with frequency $\omega>0$},
$\mathcal P(t,x)=\operatorname{Re}(P(x)e^{i\omega t})$ one obtains
\[
 \curl({\mu(x)^{-1}}\curl E)-\omega^2{\varepsilon_{\mathrm{el}}(x)} E=\omega^2P .
\]
This is
\eqref{eq:Maxwell} with {$u=E$,} $V=\omega^2{\varepsilon_{\mathrm{el}}}$ and $\omega^2P=h_\lambda(x,E)$;
see \cite{BaM2015,BaM,BaMsurvey} for the derivation and further
references. The additional term in \eqref{eq:magnetic} corresponds to a
nonlinear relation between the magnetic field and the magnetic induction.
Operators of $p$-curl type also appear in models of superconductivity, see
\cite{MRS} and the references therein.

Weak solutions of \eqref{eq:Maxwell} are critical points of
\begin{equation}\label{eq:physical-energy}
 J_\lambda(u)=\frac12 Q(u)-\int_\Omega H_\lambda(x,|u|)\dx,
 \qquad
 Q(u)=\int_\Omega\left({\mu(x)^{-1}}\curl u\cdot\curl u-{V(x)}u\cdot u\right)\dx ,
\end{equation}
where
\[
 F(x,s)=\int_0^s f(x,{\varsigma})\,d{\varsigma},\qquad
 H_\lambda(x,s)=F(x,s)-\frac\lambda q\beta(x)|s|^q .
\]

The quadratic form $Q$ is negative definite on the infinite-dimensional
space of gradient fields, so $J_\lambda$ is strongly indefinite. Moreover,
the energy space does not embed compactly into $L^p(\Omega,\R^3)$.
Bartsch and Mederski \cite{BaM2015,BaM} overcame these difficulties by
means of the Helmholtz decomposition and a minimization of the energy on
the Nehari--Pankov manifold. This method goes back to Pankov \cite{Pankov}
and to Szulkin and Weth \cite{SW09,SW10}. It was further developed by
Mederski \cite{Mederski2016} and by de Paiva, Kryszewski and Szulkin
\cite{dPKS} under weaker assumptions on the nonlinearity. Surveys of the
curl--curl problem can be found in \cite{BaMsurvey,MederskiSciChina} for
bounded domains and in \cite{MSchino} for $\R^3$. The critical exponent
was treated in \cite{Mederski2018,MSz2021}, where \cite{MSz2021} also
contains a Sobolev-type inequality for the curl operator. For the
curl--curl problem in $\R^3$ we refer to
\cite{ABDF,BF,BDPR,Mederski2015,MSS}.

The abstract theorem \cite[Theorem 4.2]{BaM} (see also
\cite[Theorem 4.1]{BaM2015}) concerns functionals
$J(u)=\frac12\|u^+\|^2-I(u)$ on $X=X^+\oplus\widetilde X$. Here $X$ is a
Banach space, $X^+$ is a Hilbert space, $\widetilde X$ is a closed
complement of $X^+$, and $u^+$ denotes the $X^+$-component of $u$. The
theorem requires $I(u)\ge I(0)=0$ for all $u\in X$. In the application to
\eqref{eq:Maxwell} this corresponds to $F\ge0$, which is part of
condition (F4) in \cite{BaM}. This condition fails for $H_\lambda$ when
$\lambda>0$. Strongly indefinite Schr\"odinger equations with a
sign-changing nonlinear part were studied in \cite{BiM,BB,BBS,BSurvey},
and in \cite{Blarge} for large values of the parameter $\lambda$. For the
curl--curl problem in $\R^3$ with such nonlinearities, cylindrically
symmetric solutions reduce the problem to a scalar Schr\"odinger equation
with a singular potential, see \cite{Bcurl,BB,BBS}. In the present paper
we work on a bounded domain in the full space of vector fields, without
any symmetry.

We denote by $\|\cdot\|_s$ the norm in $L^s(\Omega)$ for scalar or vector
fields, and by $H_0(\mathrm{curl};\Omega)$ the closure of
$C_c^\infty(\Omega,\R^3)$ in the norm
$(\|u\|_2^2+\|\curl u\|_2^2)^{1/2}$. Following \cite[Section 2]{BaM} we
assume the following.
\begin{enumerate}[label=\textup{(L\arabic*)},ref=\textup{(L\arabic*)},leftmargin=13mm]
\item\label{L1} $\mu,V\in L^\infty(\Omega,\R^{3\times3})$ are symmetric
 and uniformly positive definite.
\item\label{L2} For some $2<p<6$ the space
\[
 \V=\left\{v\in H_0(\mathrm{curl};\Omega):
 \int_\Omega {V(x)}v\cdot\varphi\dx=0
 \text{ for all }\varphi\in C_c^\infty(\Omega,\R^3)
 \text{ with }\curl\varphi=0\right\}
\]
 is compactly embedded into $L^p(\Omega,\R^3)$.
\end{enumerate}
If $\partial\Omega$ is of class $C^2$ and $V$ is Lipschitz continuous, then
\ref{L2} holds for every $2<p<6$ \cite[Proposition 3.1]{BaM}. By
\cite[Corollary 3.3]{BaM}, the eigenvalue problem
\begin{equation}\label{eq:eigen}
 \curl({\mu(x)^{-1}}\curl v)=\xi {V(x)}v\ \text{ in }\Omega,
 \qquad \nu\times v=0\ \text{ on }\partial\Omega,
 \qquad v\in\V,
\end{equation}
has a sequence of eigenvalues $0<\xi_1<\xi_2<\dots\to\infty$ with
finite-dimensional eigenspaces. We denote by $\V_0$ the eigenspace of
$\xi=1$, with $\V_0=\{0\}$ if $1$ is not an eigenvalue; the case
$\V_0\ne\{0\}$ will be called resonant.

Let $p$ be as in \ref{L2} and fix $2<q<\theta\le p$. We assume:
\begin{enumerate}[label=\textup{(R\arabic*)},ref=\textup{(R\arabic*)},leftmargin=13mm]
\item\label{R1} $f\colon\Omega\times\R\to\R$ is a Carath\'eodory
 function, odd in the second variable, and there are $0<a_0\le a_1$ such
 that
 \begin{equation}\label{eq:f-growth}
  a_0s^{p-1}\le f(x,s)\le a_1s^{p-1}\qquad\text{for }s\ge0 .
 \end{equation}
\item\label{R2} The function $s\mapsto f(x,s)/s^{\theta-1}$ is
 nondecreasing on $(0,\infty)$.
\item\label{R3} $\beta\in L^\infty(\Omega)$ and
 $0<\beta_0\le\beta(x)\le\beta_1$.
\end{enumerate}
All inequalities hold for a.e.\ $x\in\Omega$. By \eqref{eq:f-growth} and
\ref{R3}, for $\lambda>0$ we have $H_\lambda(x,s)<0$ for small $s>0$ and
$H_\lambda(x,s)>0$ for large $s$.

Let $X=W_0^p(\mathrm{curl};\Omega)$ be the closure of
$C_c^\infty(\Omega,\R^3)$ in the norm
$\|u\|_X=(\|u\|_p^2+\|\curl u\|_2^2)^{1/2}$. Then $J_\lambda\in C^1(X,\R)$
and its critical points are the weak solutions of \eqref{eq:Maxwell}. A
\emph{ground state} is a critical point $u\ne0$ {of $J_\lambda$ such that
$J_\lambda(u)\le J_\lambda(\hat u)$ for every critical point $\hat u\ne0$ of
$J_\lambda$}.

By \cite[Sections 2 and 3]{BaM} we have the Helmholtz decomposition
$X=\V\oplus\W$, $\W=\{w\in X:\curl w=0\}$, and the spectral decomposition
$\V=\V^-\oplus\V_0\oplus\V^+$, where $\V^-$ is spanned by the
eigenfunctions of \eqref{eq:eigen} with $\xi<1$ and $\V^+$ is the closed
span of those with $\xi>1$. We have
\begin{equation}\label{eq:splitting}
 X=Z\oplus Y, \qquad\mbox{where}\qquad Z=\V^+\oplus\V_0,\qquad Y=\V^-\oplus\W .
\end{equation}
Then $Q\ge0$ on $Z$, $Q=0$ on $\V_0$, and $Q<0$ on $Y\setminus\{0\}$. The
Nehari--Pankov manifold is
\begin{equation}\label{eq:physical-N}
 \N_\lambda=\left\{u\in X\setminus Y:\ J_\lambda'(u)u=0,\
 J_\lambda'(u)y=0\text{ for all }y\in Y\right\}.
\end{equation}

\begin{theorem}\label{thm:ground-state}
Assume \ref{L1}, \ref{L2} and \ref{R1}--\ref{R3}. There is $\lambda_0>0$
such that for every $\lambda\in(0,\lambda_0)$ problem \eqref{eq:Maxwell}
has a ground state $u_\lambda\in X$, and
\begin{equation}\label{eq:main-level}
 J_\lambda(u_\lambda)=\inf_{\N_\lambda}J_\lambda
 =\inf_{z\in Z\setminus\{0\}}\ \max_{t\ge0,\ y\in Y}J_\lambda(tz+y)>0 .
\end{equation}
Moreover, for every $\lambda\in(0,\lambda_0)$ problem \eqref{eq:Maxwell}
has a sequence of solutions $(u_k)\subset X$ such that
$J_\lambda(u_k)\to\infty$ as $k\to\infty$.
\end{theorem}

 In \cite{BaM} the kernel
$\V_0$ belongs to the space on which the functional is nonpositive. This
is not possible here{:} if $0\ne v^0\in\V_0$, then $Q(v^0)=0$ and
\[
 J_\lambda(tv^0)=\frac{\lambda t^q}{q}\int_\Omega\beta(x)|v^0|^q\dx
               -\int_\Omega F(x,t|v^0|)\dx
 \ge\frac{\lambda\beta_0t^q}{q}\|v^0\|_q^q-\frac{a_1t^p}{p}\|v^0\|_p^p>0
\]
for small $t>0$. Therefore $\V_0$ is included in $Z$. Since $Q$ is degenerate on $Z$, we apply the abstract theorem with the norm
$\|z\|_Z^2=Q(v^+)+\int_\Omega {V(x)}v^0\cdot v^0\dx$, $z=v^++v^0${,
$v^+\in\V^+$}; see
\eqref{eq:split-norms}.

{If $\V_0=\{0\}$, the assertion of Theorem~\ref{thm:ground-state} holds
also for $\lambda=0$, since then Lemma~\ref{lem:assumptions}(d) gives
\ref{AA4} for $\lambda=0$ and the rest of the proof does not change. This
recovers the existence of a ground state obtained in \cite{BaM} for
$f(x,s)=\alpha(x)|s|^{p-2}s$.}

Theorem~\ref{thm:ground-state} applies to $f(x,s)=\alpha(x)|s|^{p-2}s$ with
$0<\alpha_0\le\alpha\le\alpha_1$ and $\theta=p$. Conditions \ref{R1} and
\ref{R2} require no differentiability of $f(x,\cdot)$. For instance,
\[
 f(x,s)=\alpha(x)\left(1+\min\left\{1,(|s|-1)_+^{1/2}\right\}\right)|s|^{p-2}s
\]
satisfies \ref{R1}, \ref{R2} with $\theta=p$, but $f(x,\cdot)$ is not even
locally Lipschitz continuous at $|s|=1$.

Weak solutions of \eqref{eq:magnetic} are the critical points of {$\JJ_{\lambda,\tau}\colon X\to\R$} given by
\begin{equation}\label{eq:perturbed}
 \JJ_{\lambda,\tau}(u)=J_\lambda(u)+\frac{\tau}{r}\int_\Omega|\curl u|^r\dx ,
 \qquad u\in X.
\end{equation}
For this problem we assume
\begin{equation}\label{eq:first}
 \xi_1=\min_{v\in\V\setminus\{0\}}
 \frac{\int_\Omega{\mu(x)^{-1}}\curl v\cdot\curl v\dx}
      {\int_\Omega {V(x)}v\cdot v\dx}\ \ge\ 1 ,
\end{equation}
i.e.\ $\V^-=\{0\}$. Then $Z=\V$, $Y=\W$, and
$\|\curl(u+w)\|_r=\|\curl u\|_r$ for $w\in\W$. We put
\[
 \N_{\lambda,\tau}=\left\{u\in X\setminus\W:\ \JJ_{\lambda,\tau}'(u)u=0,\
 \JJ_{\lambda,\tau}'(u)w=0\text{ for all }w\in\W\right\}.
\]

\begin{theorem}\label{thm:magnetic}
Assume \ref{L1}, \ref{L2}, \ref{R1}--\ref{R3} and \eqref{eq:first}. There
is $\lambda_0>0$, independent of $\tau$ and $r$, such that for all
$\lambda\in[0,\lambda_0)$, $\tau>0$ and $r\in(1,2)$ problem
\eqref{eq:magnetic} has a ground state $u_{\lambda,\tau}\in X$, and
\begin{equation}\label{eq:magnetic-level}
 \JJ_{\lambda,\tau}(u_{\lambda,\tau})=\inf_{\N_{\lambda,\tau}}\JJ_{\lambda,\tau}
 =\inf_{z\in\V\setminus\{0\}}\ \max_{t\ge0,\ w\in\W}\JJ_{\lambda,\tau}(tz+w)>0 .
\end{equation}
Moreover, for all such $\lambda$, $\tau$ and $r$ problem
\eqref{eq:magnetic} has a sequence of solutions $(u_k)\subset X$ such that
$\JJ_{\lambda,\tau}(u_k)\to\infty$ as $k\to\infty$.
\end{theorem}

If $\xi_1=1$ and $0\ne v^0\in\V_0$, then $J_0(tv^0)=-\int_\Omega F(x,t|v^0|)\dx<0$, whereas
\[
 \JJ_{0,\tau}(tv^0)=\frac{\tau t^r}{r}\|\curl v^0\|_r^r-\int_\Omega F(x,t|v^0|)\dx>0
\]
for small $t>0$, because $r<2<p$ and $\curl v^0\ne0$. Thus at
resonance the $r$-curl term plays the role of the term $-\lambda\beta|u|^{q-2}u$,
which is why $\lambda=0$ is admissible in Theorem~\ref{thm:magnetic}.

Quasilinear $p$-curl--curl problems have recently attracted attention
also in the strongly indefinite setting. Mederski and Szulkin \cite{MSzOpt}
proved the existence of optimizers of a Sobolev-type inequality for the
$s$-curl operator in $\R^3$. These optimizers yield ground states of
$\curl(|\curl u|^{s-2}\curl u)=|u|^{s^*-2}u$ in $\R^3$, where $1<s<3$ and
$s^*=3s/(3-s)$. Their approach is a direct minimization of the energy on a
Nehari-type set, and it does not use Palais--Smale sequences. This set is
contained in the set of fields with $\dv(|u|^{s^*-2}u)=0$, i.e.\ of fields
at which the derivative of the energy vanishes on the kernel of the curl
operator. A quasilinear fourth-order curl--curl equation appears in
\cite{AMSz}. Problem \eqref{eq:magnetic} differs from the one in
\cite{MSzOpt} in several respects. The domain $\Omega$ is bounded, and the
principal part is the sum of the linear operator
$\curl(\mu(x)^{-1}\curl\,\cdot\,)$ and of the $r$-curl operator with
$1<r<2$, so it is not homogeneous. Moreover, the linear part may be
resonant, and the nonlinearity $h_\lambda$ changes sign. Accordingly, our
approach is different. We write $\JJ_{\lambda,\tau}$ in the form
$\frac12\|u^+\|^2-I(u)$ with a Hilbert space $X^+$, where the $r$-curl
term is a part of $I$. Then we apply an abstract Nehari--Pankov theorem
(Theorem~\ref{thm:abstract}) in which $I$ is required to be nonnegative
only on $\widetilde X$, and we obtain the ground state from a bounded
Palais--Smale sequence on the Nehari--Pankov manifold.

If $V=\omega^2{\varepsilon_{\mathrm{el}}}$ with $\omega>0$, let $\omega_1^2$ be the first
positive eigenvalue of $\curl({\mu(x)^{-1}}\curl v)={\Lambda}\,{\varepsilon_{\mathrm{el}}(x)} v$,
$\nu\times v=0$. The space $\V$ does not change if $V$ is multiplied by a
positive constant, hence $\xi_1=\omega_1^2/\omega^2$ and \eqref{eq:first}
means $0<\omega\le\omega_1$. 

\begin{proposition}\label{prop:diameter}
Assume \ref{L1}, \ref{L2} and let $\Omega$ be convex. Then
\begin{equation}\label{eq:diameter-bound}
 \xi_1\ge
 \frac{\pi^2}{\|\mu\|_{L^\infty}\|V\|_{L^\infty}(\diam\Omega)^2},
\end{equation}
where $\|\mu\|_{L^\infty}=\operatorname*{ess\,sup}_{x\in\Omega}|\mu(x)|$ and
$|\cdot|$ is the operator norm on $\R^{3\times3}$. In particular,
\eqref{eq:first} holds if
$\|\mu\|_{L^\infty}\|V\|_{L^\infty}(\diam\Omega)^2\le\pi^2$.
\end{proposition}

For $V=\omega^2{\varepsilon_{\mathrm{el}}}$ this gives \eqref{eq:first} for
$0<\omega\le\pi\left(\diam\Omega\,\|\mu\|_{L^\infty}^{1/2}\|{\varepsilon_{\mathrm{el}}}\|_{L^\infty}^{1/2}\right)^{-1}$.
For the cube $\Omega=(0,L)^3$ with $\mu=\mathrm{Id}$ and $V=a\,\mathrm{Id}$,
condition \eqref{eq:first} reads $aL^2\le2\pi^2$, while
Proposition~\ref{prop:diameter} gives the sufficient condition
$3aL^2\le\pi^2$; for $L=\pi$ and $a=2$ we have $\xi_1=1$ and
$\dim\V_0=3$ (Example~\ref{ex:cube}).

Both theorems are derived from Theorem~\ref{thm:abstract}, which is a version of
\cite[Theorem 4.2]{BaM}. In Theorem~\ref{thm:abstract} the assumption $I(u)\ge I(0)=0$ for
all $u\in X$ is replaced by
\[
 I(0)=0,\qquad I(v)\ge0\quad\text{for }v\in\widetilde X ,
\]
while the other assumptions are those of \cite{BaM}.
Under the global condition, $\|u^+\|$ is bounded away from zero on the
Nehari--Pankov manifold, because $J$ is bounded away from zero there and
$J(u)\le\frac12\|u^+\|^2$. Under the weaker condition above this requires
a different argument (see Lemma~\ref{lem:nonempty}(iii)).

For \eqref{eq:Maxwell}, the nonlinear part $I_\lambda$ in
\eqref{eq:resonant-I} takes negative values on $Z$, but
$I_\lambda(u)\ge-C\lambda^{(p-2)/(p-q)}\|z\|_Z^2$ {for $u=z+y$, $z\in Z$,
$y\in Y$, and small $\lambda>0$}. After replacing the norm
of $Z$ by an equivalent one, \cite[Theorem 4.2]{BaM} applies
(Proposition~\ref{prop:renorming} and Remark~\ref{rem:renorming}){.} 
For \eqref{eq:magnetic}, on the
other hand,
\[
 \lim_{t\to0^+}\frac{\JJ_{\lambda,\tau}(tv)}{t^2}=+\infty
 \qquad\text{for every }v\in X\text{ with }\curl v\ne0 .
\]
Hence $\JJ_{\lambda,\tau}$ cannot be written as
$\frac12\|Pu\|^2-\widehat I(u)$ with $\widehat I\ge0$, where $P$ is a
bounded linear projection onto a closed subspace endowed with a Hilbert
norm, whatever splitting and equivalent norm are used (see
Proposition~\ref{prop:renorming}(b)). Therefore
Theorem~\ref{thm:abstract} is needed in this case.

Section~\ref{sec:abstract} contains Theorem~\ref{thm:abstract} and its
proof. Theorem~\ref{thm:ground-state} is proved in
Section~\ref{sec:application}, and Proposition~\ref{prop:diameter} and
Theorem~\ref{thm:magnetic} in Section~\ref{sec:magnetic}.

\section{Critical point theory}\label{sec:abstract}

Let $X$ be a reflexive Banach space and $X=X^+\oplus\tX$ a topological
direct sum, where $X^+\ne\{0\}$ is a Hilbert space\ {with inner product
$\langle\cdot,\cdot\rangle$}. We write
$u=u^++\widetilde u$ with $u^+\in X^+$, $\widetilde u\in\tX$, and use the
equivalent norm $\|u\|=(\|u^+\|^2+\|\widetilde u\|^2)^{1/2}$. As in
\cite{KS,BaM2015,BaM}, we write $u_n\xrightarrow{\T}u$ if $u_n^+\to u^+$
in $X^+$ and $\widetilde u_n\weak\widetilde u$ in $\tX$. We consider
\begin{equation}\label{eq:abstract-functional}
 J(u)=\frac12\|u^+\|^2-I(u),\qquad I\in C^1(X,\R),
\end{equation}
the Nehari--Pankov manifold
\begin{equation}\label{eq:N}
 \N=\left\{u\in X\setminus\tX:\ J(u)>0,\ J'(u)u=0,\
 J'(u)v=0\text{ for all }v\in\tX\right\},
\end{equation}
the unit sphere $SX^+=\{e\in X^+:\|e\|=1\}$ and, for $e\in SX^+$,
\[
 \widehat X(e)=\{te+v:\ t\ge0,\ v\in\tX\}.
\]
We assume:
\begin{enumerate}[label=\textup{(A\arabic*)},ref=\textup{(A\arabic*)},leftmargin=13mm]
\item\label{AA1} $I(0)=0$ and $I(v)\ge0$ for all $v\in\tX$.
\item\label{AA2} If $u_n\xrightarrow{\T}u$, then $I(u)\le\liminf_{n\to\infty}I(u_n)$.
\item\label{AA3} If $u_n\xrightarrow{\T}u$ and $I(u_n)\to I(u)$, then $u_n\to u$ in $X$.
\item\label{AA4} There is {$r_0>0$} such that $a:=\inf_{e\in SX^+}J({r_0}e)>0$.
\end{enumerate}
\begin{enumerate}[label=\textup{(B\arabic*)},ref=\textup{(B\arabic*)},leftmargin=13mm]
\item\label{BB1} $\|u^+\|+I(u)\to\infty$ as $\|u\|\to\infty$.
\item\label{BB2} $I(t_nu_n)/t_n^2\to\infty$ whenever $t_n\to\infty$ and
 $u_n^+\to u^+\ne0$ in $X^+$.
\item\label{BB3} For every $u\in\N$, $t\ge0$ and $v\in\tX$ with $tu+v\ne u$,
\[
 I'(u)\left(\frac{t^2-1}{2}u+tv\right)+I(u)-I(tu+v)<0 .
\]
\end{enumerate}
Apart from \ref{AA1}, these are the assumptions of \cite[Section 4]{BaM};
there \ref{AA1} is replaced by $I(u)\ge I(0)=0$ for all $u\in X$. 

If $u\in\N$, then $I'(u)u=\|u^+\|^2$ and $I'(u)v=0$ for $v\in\tX$, so the
left-hand side in \ref{BB3} equals $J(tu+v)-J(u)$. Hence \ref{BB3} means
\begin{equation}\label{eq:cone-J}
 J(tu+v)<J(u)\qquad\text{for all }t\ge0,\ v\in\tX\text{ with }tu+v\ne u .
\end{equation}
We say that $J$ is coercive on $\N$ if $J(u)\to\infty$ as $\|u\|\to\infty$,
$u\in\N$, and that $J$ satisfies $(PS)_c^{\T}$ in $\N$ if every sequence
$(u_n)\subset\N$ with $J(u_n)\to c$ and $J'(u_n)\to0$ in $X^*$ has a
$\T$-convergent subsequence.

\begin{theorem}\label{thm:abstract}
Assume \ref{AA1}--\ref{AA4}, \ref{BB1}--\ref{BB3}, and let $J$ be coercive
on $\N$.
\begin{enumerate}[label=\textup{(\alph*)},leftmargin=9mm]
\item For every $e\in SX^+$ the restriction $J|_{\widehat X(e)}$ has a
 unique maximum point $n(e)$, and $n\colon SX^+\to\N$ is a homeomorphism
 with inverse $u\mapsto u^+/\|u^+\|$. The set $\N$ is closed in $X$ and
 $\inf_{u\in\N}\|u^+\|>0$.
\item We have
 \[
  c:=\inf_\N J=\inf_{e\in SX^+}\ \max_{\widehat X(e)}J\ \ge a>0 ,
 \]
 and there is a bounded sequence $(u_n)\subset\N$ such that $J(u_n)\to c$
 and $J'(u_n)\to0$ in $X^*$.
\item Every critical point $u$ of $J$ with $J(u)>0$ belongs to $\N$, and
 every local minimizer of $J|_\N$ is a critical point of $J$.
\item If $J$ satisfies $(PS)_c^{\T}$ in $\N$, then $c$ is attained at a
 critical point $u_0\in\N$, and
 $J(u_0)=\min\{J(u):\ J'(u)=0,\ J(u)>0\}$.
\item If $\dim X^+=\infty$, $J$ is even and satisfies $(PS)_d^{\T}$ in $\N$ for every
 $d\in\R$, then $J$ has a sequence of critical points $(u_k)\subset\N$ such
 that $J(u_k)\to\infty$ as $k\to\infty$.
\end{enumerate}
\end{theorem}

Under the global condition $I\ge I(0)=0$, statements (a), (b), (d) and (e) are
contained in \cite[Theorem 4.1]{BaM2015} and \cite[Proposition 4.1,
Theorem 4.2]{BaM}. As in \cite{BaM2015}, $\N$ is a topological manifold
homeomorphic to $SX^+$; it need not be of class $C^1$.
{In \cite{BaM2015} the global condition $I\ge I(0)=0$ enters in an
essential way only in the estimate $\inf_{\N}\|u^+\|>0$, which there
follows from $a\le J(u)\le\frac12\|u^+\|^2$ for $u\in\N$; in the remaining
steps it is used only through $J\le0$ on $\tX$, which also follows from
\ref{AA1}. Below we give a full proof of this estimate under \ref{AA1}
(Lemma~\ref{lem:nonempty}(iii)) and only indicate the remaining, standard
arguments.}

We begin the proof of Theorem~\ref{thm:abstract} with the following lemma.

\begin{lemma}\label{lem:nonempty}
Assume \ref{AA1}, \ref{AA2}, \ref{AA4} and \ref{BB1}--\ref{BB3}.
\begin{enumerate}[label=\textup{(\roman*)},leftmargin=9mm]
\item If $e_n\to e$ in $SX^+$, $t_n\ge0$, $v_n\in\tX$ and
 $\inf_nJ(t_ne_n+v_n)>-\infty$, then $(t_ne_n+v_n)$ is bounded.
\item For every $e\in SX^+$, $J|_{\widehat X(e)}$ has a unique maximum
 point $n(e)$; moreover $n(e)\in\N$ and $\N\cap\widehat X(e)=\{n(e)\}$.
\item $J(u)\ge a$ for $u\in\N$, and there is $\rho>0$ such that
 \begin{equation}\label{eq:separation}
  \|u^+\|\ge\rho\qquad\text{for all }u\in\N .
 \end{equation}
\item $\N$ is closed in $X$.
\end{enumerate}
\end{lemma}

\begin{proof}
{(i) and (ii) follow from the arguments in the proof of
\cite[Proposition~4.2]{BaM2015}, where the global condition $I\ge0$ is used
only through $J\le0$ on $\tX$. Namely, if $t_n\to\infty$ along a subsequence,
then \ref{BB2} applied to $u_n=e_n+v_n/t_n$ gives
$J(t_ne_n+v_n)/t_n^2\to-\infty$; hence $(t_n)$ is bounded and \ref{BB1}
yields (i). In (ii), a maximum point of $J|_{\widehat X(e)}$ exists by (i),
\ref{AA2} and the reflexivity of $\tX$; by \ref{AA4} and \ref{AA1} it does
not lie in $\tX$, hence it belongs to $\N$, and by \eqref{eq:cone-J} every
point of $\N\cap\widehat X(e)$ is the unique maximum point of
$J|_{\widehat X(e)}$.}

(iii) For $u\in\N$ we have $u=n(u^+/\|u^+\|)$ by (ii), hence
$J(u)\ge J({r_0}u^+/\|u^+\|)\ge a$. Suppose that $u_n\in\N$ and
$u_n^+\to0$. Then
\[
 I(u_n)=\frac12\|u_n^+\|^2-J(u_n)\le\frac12\|u_n^+\|^2-a ,
\]
so $\|u_n^+\|+I(u_n)$ is bounded from above and $(u_n)$ is bounded by
\ref{BB1}. Passing to a subsequence, $\widetilde u_n\weak v$ in $\tX$, i.e.\
$u_n\xrightarrow{\T}v$, and \ref{AA1}, \ref{AA2} give
\[
 0\le I(v)\le\liminf_{n\to\infty}I(u_n)\le-a ,
\]
a contradiction. This proves \eqref{eq:separation}.

(iv) If $u_n\in\N$ and $u_n\to u$, then $J(u)\ge a$, $J'(u)u=0$,
$J'(u)|_{\tX}=0$ and $\|u^+\|\ge\rho$, so $u\in\N$.
\end{proof}

\begin{proof}[Proof of Theorem~\textup{\ref{thm:abstract}}]
{(a) By Lemma~\ref{lem:nonempty}, $n\colon SX^+\to\N$ is a bijection with
inverse $u\mapsto u^+/\|u^+\|$, which is continuous on $\N$ by
\eqref{eq:separation}. If $e_n\to e$ in $SX^+$, then $(n(e_n))$ is bounded by
Lemma~\ref{lem:nonempty}(i),(iii), and \ref{AA2} together with the
maximality of $n(e_n)$ on $\widehat X(e_n)$ shows that every $\T$-limit
point $w\in\widehat X(e)$ of $(n(e_n))$ satisfies $J(w)\ge J(n(e))$.
Hence $w=n(e)$ and $J(n(e_n))\to J(n(e))$, so $I(n(e_n))\to I(n(e))$, and
\ref{AA3} gives $n(e_n)\to n(e)$; cf.\ \cite[Theorem~4.1]{BaM2015}.

(b) By \cite[Proposition 32 and Corollary 33(a)]{SW10} (see also the proof of
\cite[Theorem~4.1]{BaM2015}), $\Psi=J\circ n\in C^1(SX^+,\R)$ and
$\Psi'(e)\zeta=\|n(e)^+\|\,J'(n(e))\zeta$ for $\zeta\in T_eSX^+$. Since
$J'(n(e))$ vanishes on $\R e\oplus\tX$, \eqref{eq:separation} gives
\begin{equation}\label{eq:norm-derivative}
 \|\Psi'(e)\|=\|n(e)^+\|\,\|J'(n(e))\|_{X^*}\ge\rho\,\|J'(n(e))\|_{X^*}.
\end{equation}
As $n$ is a homeomorphism, $c=\inf_{SX^+}\Psi\ge a$ by
Lemma~\ref{lem:nonempty}(iii), and Ekeland's variational principle \cite[Theorem 1.1]{Ekeland} gives a
minimizing sequence $(e_n)$ of $\Psi$ with $\Psi'(e_n)\to0$. By
\eqref{eq:norm-derivative}, $u_n=n(e_n)$ satisfies $J(u_n)\to c$ and
$J'(u_n)\to0$, and $(u_n)$ is bounded because $J$ is coercive on $\N$.}

(c) By \ref{AA1}, $J\le0$ on $\tX$, so a critical point $u$ with $J(u)>0$
lies in $X\setminus\tX$ and hence in $\N$. If $u=n(e)$ is a local
minimizer of $J|_\N$, then $e$ is a local minimizer of $\Psi$, so
$\Psi'(e)=0$ and $J'(u)=0$ by \eqref{eq:norm-derivative}.

{(d) If $(u_n)$ is the sequence from (b) and $u_n\xrightarrow{\T}u_0$
along a subsequence, then \eqref{eq:separation} and (a) give
$u_n=n(u_n^+/\|u_n^+\|)\to n(u_0^+/\|u_0^+\|)=u_0$ in $X$, as in the proof of
\cite[Theorem~4.1(b)]{BaM2015}; hence $u_0\in\N$, $J(u_0)=c$ and
$J'(u_0)=0$. The last assertion follows from (c).}

(e) Since $J$ is even and $\widehat X(-e)=-\widehat X(e)$, the uniqueness
in (a) gives $n(-e)=-n(e)$, so $\Psi=J\circ n$ is even; by (b), $\Psi\ge a>0$.
Moreover, $\Psi$ satisfies the Palais--Smale condition on $SX^+$. Indeed, if
$\Psi(e_n)\to d$ and $\Psi'(e_n)\to0$, then $u_n=n(e_n)\in\N$ satisfies
$J(u_n)\to d$ and, by \eqref{eq:norm-derivative}, $J'(u_n)\to0$; by
$(PS)_d^{\T}$, along a subsequence $u_n\xrightarrow{\T}u_0$, and, as in the
proof of (d), $e_n=u_n^+/\|u_n^+\|\to u_0^+/\|u_0^+\|$ by
\eqref{eq:separation}. Since $\dim X^+=\infty$, the unit sphere
$SX^+$ contains compact symmetric sets of arbitrarily large genus, and the
Ljusternik--Schnirelmann theory on $C^1$-manifolds \cite[Corollary~4.1]{Sz88}
yields infinitely many pairs of critical points of $\Psi$. As $\Psi$
satisfies the Palais--Smale condition, the sets of critical points at each
level are compact and have finite genus, so the minimax values of $\Psi$
are unbounded. By \eqref{eq:norm-derivative}, $n$ maps critical points of
$\Psi$ onto critical points of $J$ in $\N$, which gives (e); cf.\ the proof
of \cite[Theorem~4.1(c)]{BaM2015}, where the global condition $I\ge0$ is used
only through $J\le0$ on $\tX$.

\end{proof}

We now compare Theorem~\ref{thm:abstract} with the global condition $I\ge I(0)=0$ of \cite{BaM}.

\begin{proposition}\label{prop:renorming}
Let $J$ be given by \eqref{eq:abstract-functional}.
\begin{enumerate}[label=\textup{(\alph*)},leftmargin=9mm]
\item Suppose that the assumptions of Theorem~\ref{thm:abstract} hold and
 that $I(u)\ge-M\|u^+\|^2$ for some $M\ge0$ and all $u\in X$. Let
 $\|u^+\|_M=(1+2M)^{1/2}\|u^+\|$ and $I_M(u)=I(u)+M\|u^+\|^2$. Then
 $J(u)=\frac12\|u^+\|_M^2-I_M(u)$, $I_M\ge I_M(0)=0$ on $X$, and $J$
 satisfies all assumptions of \cite[Theorem 4.2(a),(b)]{BaM} with respect
 to $\|\cdot\|_M$.
\item If $\limsup_{t\to0^+}J(tu)/t^2=+\infty$ for some $u\in X$, then
 there are no closed subspace $X_1\subset X$, bounded linear projection
 $P\colon X\to X_1$, Hilbert norm $|\cdot|$ on $X_1$ and functional
 $I_1\ge0$ such that $J(u)=\frac12|Pu|^2-I_1(u)$ for all $u\in X$.
\end{enumerate}
\end{proposition}

\begin{proof}
(a) The identity for $J$ and $I_M\ge0$ are clear. The topology $\T$ does
not change, and $u\mapsto M\|u^+\|^2$ is $\T$-continuous, so \ref{AA2} and
\ref{AA3} hold for $I_M$. The sphere of radius $(1+2M)^{1/2}{r_0}$ with respect
to $\|\cdot\|_M$ is the sphere of radius ${r_0}$ with respect to $\|\cdot\|$,
which gives \ref{AA4}. Since $I_M\ge I$ and $\|\cdot\|_M\ge\|\cdot\|$,
\ref{BB1} and \ref{BB2} hold. For $u\in X$, $t\ge0$ and $v\in\tX$,
\[
 2M\left\langle u^+,\frac{t^2-1}{2}u^+\right\rangle+M\|u^+\|^2-M\|tu^+\|^2=0,
\]
so the expression in \ref{BB3} is the same for $I$ and $I_M$. Finally,
$\N$, coercivity on $\N$ and $(PS)_c^{\T}$ depend only on $J$, the
splitting and the topology of $X$.

(b) Such a representation would give $J(tu)/t^2\le\frac12|Pu|^2$ for all
$t>0$.
\end{proof}

\section{The semilinear problem}\label{sec:application}

Throughout this section we assume \ref{L1}, \ref{L2} and
\ref{R1}--\ref{R3}.

We write
\[
 (u,{\psi})_V=\int_\Omega {V(x)}u\cdot {\psi}\dx,\qquad
 {\mathfrak a}(u,{\psi})=\int_\Omega{\mu(x)^{-1}}\curl u\cdot\curl {\psi}\dx,
\]
so that $Q(u)={\mathfrak a}(u,u)-(u,u)_V$. By \cite[Sections 2 and 3]{BaM}, $\V\subset X$,
$X=\V\oplus\W$ is a topological direct sum, ${\mathfrak a}$ is an inner product on
$\V$ which induces a norm equivalent to $\|\cdot\|_X$, and
$(v,w)_V=0$ for $v\in\V$, $w\in\W$. The spaces $\V^-$, $\V_0$, $\V^+$ are
orthogonal with respect to ${\mathfrak a}$ and to $(\cdot,\cdot)_V$, and $\V^-$, $\V_0$
are finite-dimensional. For $u\in X$ we write
\begin{equation}\label{eq:decomp}
 u=z+y,\qquad z=v^++{v^0}\in Z,\quad y=v^-+w\in Y,
\end{equation}
with $v^\pm\in\V^\pm$, ${v^0}\in\V_0$, $w\in\W$, and set
\begin{equation}\label{eq:split-norms}
 \|z\|_Z^2=Q(v^+)+({v^0},{v^0})_V,\qquad b(y)=-Q(v^-)+(w,w)_V .
\end{equation}
Let $\xi_+$ be the smallest eigenvalue of \eqref{eq:eigen} greater than $1$.
Since $Q(v^+)\ge(1-\xi_+^{-1}){\mathfrak a}(v^+,v^+)$, $\|\cdot\|_Z$ is a Hilbert norm on
$Z$ equivalent to ${\mathfrak a}^{1/2}$; in particular $Z$ is compactly embedded into
$L^p(\Omega,\R^3)$. By orthogonality, $Q(u)=Q(v^+)-b(y)$, hence
\begin{equation}\label{eq:resonant-I}
 J_\lambda(u)=\frac12\|z\|_Z^2-I_\lambda(u),\qquad
 I_\lambda(u)=\frac12({v^0},{v^0})_V+\frac12b(y)+\int_\Omega H_\lambda(x,|u|)\dx .
\end{equation}
If $\V^-\ne\{0\}$ and $\xi_-<1$ is the largest eigenvalue below $1$, then
$(1-\xi_-)(v^-,v^-)_V\le-Q(v^-)\le(v^-,v^-)_V${; if $\V^-=\{0\}$, then
$b(y)=(y,y)_V$}. Together with \ref{L1} this
gives $\delta>0$ and $C>0$ such that
\begin{equation}\label{eq:b-bounds}
 \delta\|y\|_2^2\le b(y)\le(y,y)_V,\qquad
 (z,z)_V+(y,y)_V=(u,u)_V\le C\|u\|_2^2 .
\end{equation}
As $\V^-$ is finite-dimensional,
$\|\curl v^-\|_2\le C\|v^-\|_2\le C\|u\|_2$, and therefore
\begin{equation}\label{eq:X-norm-bound}
 \|y\|_X\le C\|y\|_p\quad(y\in Y),\qquad
 \|u\|_X\le C\left(\|z\|_Z+\|u\|_p\right)\quad(u\in X).
\end{equation}
In particular $\|\cdot\|_p$ is an equivalent norm on $Y$.

We put
\begin{equation}\label{eq:PG}
 \PP(u)=\int_\Omega f(x,|u|)|u|\dx,\qquad
 \GG(u)=\int_\Omega\beta(x)|u|^q\dx .
\end{equation}
By \ref{R1} and \ref{R3}, $J_\lambda\in C^1(X,\R)$ and
\begin{equation}\label{eq:Jderivative}
 J_\lambda'(u){\psi}={\mathfrak a}(u,{\psi})-(u,{\psi})_V-\int_\Omega h_\lambda(x,u)\cdot {\psi}\dx,
 \qquad J_\lambda'(u)u=Q(u)-\PP(u)+\lambda\GG(u).
\end{equation}
Integrating \eqref{eq:f-growth} and writing
$F(x,s)=\int_0^s\frac{f(x,{\varsigma})}{{\varsigma}^{\theta-1}}{\varsigma}^{\theta-1}\,d{\varsigma}$,
we get from \ref{R2}
\begin{equation}\label{eq:primitive-bounds}
 \frac{a_0}{p}s^p\le F(x,s)\le\frac{a_1}{p}s^p,
 \qquad \theta F(x,s)\le f(x,s)s\qquad\text{for }s\ge0 .
\end{equation}
With $\sigma=(p-2)/(p-q)$, Young's inequality gives for every
$\varepsilon>0$ a constant $C_\varepsilon$ such that
\begin{equation}\label{eq:absorb-q}
 \lambda {s}^{q-2}\le\varepsilon {s}^{p-2}+C_\varepsilon\lambda^\sigma
 \qquad\text{for }{s}\ge0,\ \lambda\ge0 .
\end{equation}
In this section $c,C$ denote positive constants which may change from line
to line and depend only on $\Omega,\mu,V,p,q,\theta,a_0,a_1,\beta_0,\beta_1$
and on {a number
$\gamma\in(q,\theta)$, which we fix now once and for all (e.g.\
$\gamma=(q+\theta)/2$)};
they do not depend on $\lambda\in[0,1]$.

For $A\in\R^3$ let $\ff(x,A)=f(x,|A|)A/|A|$ if $A\ne0$, $\ff(x,0)=0$; thus
$\ff(x,A)$ is the gradient of $A\mapsto F(x,|A|)$. For $A,B\in\R^3$,
$t\ge0$ and $s>2$ we define
\begin{align*}
 D_s(A;t,B)&=\frac{|tA+B|^s-|A|^s}{s}
 -|A|^{s-2}A\cdot\left(\frac{t^2-1}{2}A+tB\right),\\
 D_F(x,A;t,B)&=F(x,|tA+B|)-F(x,|A|)
 -\ff(x,A)\cdot\left(\frac{t^2-1}{2}A+tB\right),\\
 \mathcal D_\lambda(x,A;t,B)&=D_F(x,A;t,B)-\lambda\beta(x)D_q(A;t,B),
\end{align*}
and, for $s>1$ and $t\ge0$,
\[
 \varphi_s(t)=\frac{t^s-1}{s}-\frac{t^2-1}{2}.
\]

\begin{lemma}\label{lem:Ds}
Let $s>2$.
\begin{enumerate}[label=\textup{(\alph*)},leftmargin=9mm]
\item $\varphi_s>0$ on $[0,\infty)\setminus\{1\}$,
 $\lim_{t\to1}\varphi_s(t)/(t-1)^2=(s-2)/2$, and for fixed $t\ge0$ the map
 $s\mapsto\varphi_s(t)$ is nondecreasing. Moreover there are
 $0<c_s\le C_s$ such that
 \begin{equation}\label{eq:phi-bounds}
  c_s\left((t-1)^2+|t-1|^s\right)\le\varphi_s(t)
  \le C_s\left((t-1)^2+|t-1|^s\right)\qquad(t\ge0).
 \end{equation}
\item For $A\ne0$, $B\in\R^3$ and $t\ge0$,
 \begin{equation}\label{eq:Ds-identity}
  D_s(A;t,B)=\frac12|A|^{s-2}|B|^2+|A|^s\varphi_s\left(\frac{|tA+B|}{|A|}\right),
 \end{equation}
 and $D_s(0;t,B)=|B|^s/s$. In particular $D_s\ge0$.
\item There are $0<c_s'\le C_s'$ such that for $0\le t\le3/2$ and
 $A,B\in\R^3$
 \begin{equation}\label{eq:Dpower-two-sided}
  c_s'\,\Theta_s\le D_s(A;t,B)\le C_s'\,\Theta_s,\qquad
  \Theta_s=(t-1)^2|A|^s+|A|^{s-2}|B|^2+|B|^s .
 \end{equation}
\end{enumerate}
\end{lemma}

\begin{proof}
(a) We have $\varphi_s(1)=\varphi_s'(1)=0$, $\varphi_s''(1)=s-2$, and
$\varphi_s'(t)=t(t^{s-2}-1)$ has the sign of $t-1$. Moreover
$\varphi_s(0)=\frac12-\frac1s>0$ and $\varphi_s(t)/t^s\to1/s$ as
$t\to\infty$. Hence the quotient $\varphi_s(t)/((t-1)^2+|t-1|^s)$ is
continuous and positive on $[0,\infty)\setminus\{1\}$ with positive finite
limits at $t=1$ and $t=\infty$, which gives \eqref{eq:phi-bounds}. The
monotonicity in $s$ follows from
$(t^s-1)/s=\int_1^t{\varsigma}^{s-1}\,d{\varsigma}${, since
$\varsigma^{s-1}$ is nondecreasing in $s$ for $\varsigma\ge1$ and
nonincreasing for $\varsigma\le1$}.

(b) Inserting $2tA\cdot B=|tA+B|^2-t^2|A|^2-|B|^2$ into the definition of
$D_s$ gives
\[
 D_s(A;t,B)=\frac{|tA+B|^s-|A|^s}{s}-\frac{|A|^{s-2}}{2}
 \left(|tA+B|^2-|A|^2-|B|^2\right),
\]
which is \eqref{eq:Ds-identity}.

(c) For $A=0$ this is clear. Let $A\ne0$, $\varrho=|tA+B|/|A|$ and
$b=|B|/|A|$, so that $|\varrho-t|\le b$. By \eqref{eq:phi-bounds} and
\eqref{eq:Ds-identity}, $D_s(A;t,B)$ is comparable with
$|A|^s\left(b^2+(\varrho-1)^2+|\varrho-1|^s\right)$. Since $|t-1|\le1$ and
$|\varrho-1|\le|t-1|+b$, we have
$(\varrho-1)^2+|\varrho-1|^s\le C\left((t-1)^2+b^2+b^s\right)$. Conversely,
$(t-1)^2\le2(\varrho-1)^2+2b^2$; if $b\le4$, then $b^s\le4^{s-2}b^2$, and
if $b>4$, then $\varrho-1\ge b-t-1\ge b/4$, so $b^s\le4^s|\varrho-1|^s$.
Multiplying by $|A|^s$ we obtain \eqref{eq:Dpower-two-sided}.
\end{proof}

\begin{lemma}\label{lem:split}
{Let $\gamma\in(q,\theta)$ be as
above and put} $\kappa=a_0(\theta-\gamma)/(p-\gamma)$,
$f_0(x,s)=f(x,s)-\kappa s^{p-1}$ for $s\ge0$. Then $f_0\ge0$, the map
$s\mapsto f_0(x,s)/s^{\gamma-1}$ is nondecreasing on $(0,\infty)$, and
for all $t\ge0$ and $A,B\in\R^3$
\begin{equation}\label{eq:split-power}
 D_F(x,A;t,B)\ge\kappa D_p(A;t,B)+m(x,A)\,D_\gamma(A;t,B),\qquad
 m(x,A)=\frac{f_0(x,|A|)}{|A|^{\gamma-1}},
\end{equation}
where $m(x,0)=0$.
\end{lemma}

\begin{proof}
Let $s>{\varrho}>0$. By \ref{R2},
$f(x,{\varrho})/{\varrho}^{\gamma-1}\le(f(x,s)/s^{\theta-1})\,{\varrho}^{\theta-\gamma}$, so by
\eqref{eq:f-growth}
\[
 \frac{f(x,s)}{s^{\gamma-1}}-\frac{f(x,{\varrho})}{{\varrho}^{\gamma-1}}
 \ge a_0s^{p-\gamma}\left(1-\left(\frac{{\varrho}}{s}\right)^{\theta-\gamma}\right)
 \ge\kappa\left(s^{p-\gamma}-{\varrho}^{p-\gamma}\right),
\]
where we used {the inequality
$1-\varrho^{\theta-\gamma}\ge\frac{\theta-\gamma}{p-\gamma}\left(1-\varrho^{p-\gamma}\right)$
for $\varrho\in[0,1]$, which holds because $\theta\le p$ and the difference
of both sides is nonincreasing in $\varrho$ and vanishes at $\varrho=1$}. Hence $f_0(x,s)/s^{\gamma-1}$ is
nondecreasing; as it tends to $0$ when $s\to0^+$, $f_0\ge0$. With
$F_0(x,s)=F(x,s)-\kappa s^p/p$ and $s>0$, ${\varrho}\ge0$ we obtain
\[
 F_0(x,{\varrho})-F_0(x,s)=\int_s^{{\varrho}}\frac{f_0(x,{\varsigma})}{{\varsigma}^{\gamma-1}}
 {\varsigma}^{\gamma-1}\,d{\varsigma}
 \ge\frac{f_0(x,s)}{s^{\gamma-1}}\,\frac{{\varrho}^\gamma-s^\gamma}{\gamma},
\]
both for ${\varrho}\ge s$ and for ${\varrho}<s$. Taking $s=|A|$, ${\varrho}=|tA+B|$ and using
$\ff(x,A)=\kappa|A|^{p-2}A+m(x,A)|A|^{\gamma-2}A$ we get
\eqref{eq:split-power}.
\end{proof}

\begin{lemma}\label{lem:pointwise}
There are $c_0,C>0$ such that for $\lambda\in[0,1]$, $t\in[\frac12,\frac32]$,
$A,B\in\R^3$ and a.e.\ $x\in\Omega$:
\begin{enumerate}[label=\textup{(\roman*)},leftmargin=9mm]
\item $\displaystyle \mathcal D_\lambda(x,A;t,B)\ge c_0\left(|A|^{p-2}|B|^2+|B|^p\right)
 -C\lambda^\sigma|B|^2$\\[1mm]
 $\displaystyle\hphantom{\mathcal D_\lambda(x,A;t,B)\ge}
 +(t-1)^2\left(c_0f(x,|A|)|A|-C\lambda\beta(x)|A|^q\right)$;
\item $\displaystyle \mathcal D_\lambda(x,A;t,B)\ge
 \varphi_\gamma(t)f(x,|A|)|A|-\lambda\varphi_q(t)\beta(x)|A|^q
 +c_0\left(|A|^{p-2}|B|^2+|B|^p\right)-C\lambda^\sigma|B|^2$\\[1mm]
 $\displaystyle\hphantom{\mathcal D_\lambda(x,A;t,B)\ge}
 -C|t-1|\left(|A|^{p-1}+\lambda|A|^{q-1}\right)|B|$.
\end{enumerate}
\end{lemma}

\begin{proof}
(i) By Lemma~\ref{lem:split}, $m\ge0$, and by
Lemma~\ref{lem:Ds}(c) with $s=p$ and $s=\gamma$,
\[
 D_F\ge c\left(|A|^{p-2}|B|^2+|B|^p\right)
 +c(t-1)^2\left(\kappa|A|^p+f_0(x,|A|)|A|\right),
\]
where $\kappa|A|^p+f_0(x,|A|)|A|=f(x,|A|)|A|$. By
Lemma~\ref{lem:Ds}(c) with $s=q$ and by \eqref{eq:absorb-q} with ${s}=|A|$
and ${s}=|B|$,
\[
 \lambda\beta(x)D_q\le C\lambda\beta(x)(t-1)^2|A|^q
 +\frac c2\left(|A|^{p-2}|B|^2+|B|^p\right)+C\lambda^\sigma|B|^2 .
\]

(ii) For $s>2$ one checks directly that
\begin{equation}\label{eq:Ds-shift}
 D_s(A;t,B)=\varphi_s(t)|A|^s+(t^{s-1}-t)|A|^{s-2}A\cdot B+D_s(tA;1,B).
\end{equation}
We insert \eqref{eq:Ds-shift} with $s=p$ and $s=\gamma$ into
\eqref{eq:split-power}. By Lemma~\ref{lem:Ds}(a), $\varphi_p\ge\varphi_\gamma\ge0$,
so the terms independent of $B$ are bounded from below by
$\varphi_\gamma(t)\left(\kappa|A|^p+f_0(x,|A|)|A|\right)=\varphi_\gamma(t)f(x,|A|)|A|$.
Since $|t^{s-1}-t|\le C|t-1|$ for $t\in[\frac12,\frac32]$ and
$m(x,A)|A|^{\gamma-1}=f_0(x,|A|)\le a_1|A|^{p-1}$, the terms linear in $B$
are bounded by $C|t-1||A|^{p-1}|B|$. Finally
$D_\gamma(tA;1,B)\ge0$ and, by Lemma~\ref{lem:Ds}(c) and $t\ge\frac12$,
$D_p(tA;1,B)\ge c(|A|^{p-2}|B|^2+|B|^p)$. The term $\lambda\beta D_q$ is
expanded by \eqref{eq:Ds-shift} with $s=q$; the part $D_q(tA;1,B)\le
C(|A|^{q-2}|B|^2+|B|^q)$ is absorbed as in (i).
\end{proof}

In Theorem~\ref{thm:abstract} we take $X^+=Z$ with the norm $\|\cdot\|_Z$,
$\tX=Y$, and $I=I_\lambda$ from \eqref{eq:resonant-I}. Then
$u_n\xrightarrow{\T}u$ means $z_n\to z$ in $Z$ and $y_n\weak y$ in $Y$.

\begin{lemma}\label{lem:assumptions}
There is $\bar\lambda\in(0,1]$ such that for $0\le\lambda\le\bar\lambda$:
\begin{enumerate}[label=\textup{(\alph*)},leftmargin=9mm]
\item $I_\lambda(u+\eta)-I_\lambda(u)-I_\lambda'(u)\eta\ge
 c\left(b(\eta)+\|\eta\|_p^p\right)$ for $u\in X$, $\eta\in Y$;
\item $I_\lambda(u)\ge\frac12({v^0},{v^0})_V+\frac12b(y)+c\|u\|_p^p-C$ for
 $u\in X$ as in \eqref{eq:decomp};
\item $J_\lambda$ satisfies \ref{AA1}--\ref{AA3}, \ref{BB1} and \ref{BB2};
\item if $\lambda>0$ or $\V_0=\{0\}$, there is $r_\lambda>0$ such that
 $J_\lambda(z)>0$ for $0<\|z\|_Z\le r_\lambda$ and
 $\inf_{\|z\|_Z=r_\lambda}J_\lambda(z)>0$; in particular \ref{AA4} holds.
\end{enumerate}
\end{lemma}

\begin{proof}
(a) Since $b$ is quadratic and $\eta$ does not change the component ${v^0}$,
\[
 I_\lambda(u+\eta)-I_\lambda(u)-I_\lambda'(u)\eta
 =\frac12b(\eta)+\int_\Omega\mathcal D_\lambda(x,u;1,\eta)\dx .
\]
By Lemma~\ref{lem:pointwise}(i) with $t=1$ and \eqref{eq:b-bounds}, the
right-hand side is at least
$(\frac12-C\lambda^\sigma\delta^{-1})b(\eta)+c_0\|\eta\|_p^p$. We choose
$\bar\lambda$ with $C\bar\lambda^\sigma\le\delta/4$.

(b) By \eqref{eq:primitive-bounds} and \eqref{eq:absorb-q},
$H_\lambda(x,s)\ge\frac{a_0}{2p}s^p-C$.

(c) \ref{AA1} follows from (a) with $u=0$. Let $z_n\to z$ in $Z$ and
$y_n\weak y$ in $Y$. By (a) applied at $z_n+y$ with $\eta=y_n-y$,
\[
 I_\lambda(z_n+y_n)\ge I_\lambda(z_n+y)+I_\lambda'(z_n+y)(y_n-y)
 +c\left(b(y_n-y)+\|y_n-y\|_p^p\right).
\]
The first term on the right tends to $I_\lambda(z+y)$ and the second to
$0$. This gives \ref{AA2}, and if $I_\lambda(z_n+y_n)\to I_\lambda(z+y)$,
then $\|y_n-y\|_p\to0$, i.e.\ $y_n\to y$ in $Y$ by \eqref{eq:X-norm-bound};
this is \ref{AA3}. If $\|z_n\|_Z+I_\lambda(u_n)$ is bounded from above,
then (b) bounds $\|z_n\|_Z$ and $\|u_n\|_p$, and \eqref{eq:X-norm-bound}
bounds $\|u_n\|_X$; this is \ref{BB1}. Let $t_n\to\infty$, $z_n\to z\ne0$ in
$Z$ and $y_n\in Y$. By \eqref{eq:b-bounds},
$\|z_n+y_n\|_p\ge c\|z_n+y_n\|_2\ge c(z_n,z_n)_V^{1/2}\ge c\|z_n\|_2$,
and by (b)
\[
 \frac{I_\lambda(t_n(z_n+y_n))}{t_n^2}\ge ct_n^{p-2}\|z_n\|_2^p-\frac C{t_n^2}
 \to\infty,
\]
which is \ref{BB2}.

(d) Let $z=v+{v^0}$, $v\in\V^+$, ${v^0}\in\V_0$. Since $\V_0$ is
finite-dimensional, $\GG({v^0})\ge c\|{v^0}\|_Z^q$, and
$|{v^0}|^q\le2^{q-1}(|z|^q+|v|^q)$ gives $\GG(z)\ge c\|{v^0}\|_Z^q-C\|v\|_Z^q$.
Using \eqref{eq:primitive-bounds} and $Z\hookrightarrow L^p$ we obtain
\begin{equation}\label{eq:positive-sphere}
 J_\lambda(z)=\frac12\|v\|_Z^2+\frac\lambda q\GG(z)-\int_\Omega F(x,|z|)\dx
 \ge\frac12\|v\|_Z^2-C\|v\|_Z^q-C\|v\|_Z^p+c\lambda\|{v^0}\|_Z^q-C\|{v^0}\|_Z^p .
\end{equation}
If $\|z\|_Z\le {r_\lambda}$ with ${r_\lambda}$ so small that $C{r_\lambda}^{q-2}+C{r_\lambda}^{p-2}\le\frac14$ and
$C{r_\lambda}^{p-q}\le\frac{c\lambda}2$, then
$J_\lambda(z)\ge\frac14\|v\|_Z^2+\frac{c\lambda}2\|{v^0}\|_Z^q$. If $\V_0=\{0\}$,
the terms with ${v^0}$ are absent and $\lambda\ge0$ is arbitrary.
\end{proof}

For $\lambda>0$ and $0\ne v\in\V^+$ we have
$I_\lambda(tv)=-\frac{\lambda t^q}{q}\GG(v)+O(t^p)<0$ for small $t>0$, so
$I_\lambda$ does not satisfy the global condition $I\ge0$ of \cite{BaM}.

\begin{lemma}\label{lem:reduction}
Let $0\le\lambda\le\bar\lambda$ and $z\in Z$. Then $y\mapsto J_\lambda(z+y)$
has exactly one critical point $w_\lambda(z)\in Y$, and $w_\lambda(z)$ is
its unique global maximum point. The map $w_\lambda\colon Z\to Y$ is
continuous, $w_\lambda(0)=0$, and $j_\lambda(z)=J_\lambda(z+w_\lambda(z))$
defines a function $j_\lambda\in C^1(Z,\R)$ with
\begin{equation}\label{eq:reduced-j}
 j_\lambda'(z)\zeta=J_\lambda'(z+w_\lambda(z))\zeta\qquad(\zeta\in Z).
\end{equation}
\end{lemma}

\begin{proof}
We have $J_\lambda(z+y)=\frac12\|z\|_Z^2-I_\lambda(z+y)$. By
Lemma~\ref{lem:assumptions}(a), $I_\lambda(z+y_2)>I_\lambda(z+y_1)+I_\lambda'(z+y_1)(y_2-y_1)$
for $y_1\ne y_2$, so $y\mapsto I_\lambda(z+y)$ is strictly convex on $Y$ and
each of its critical points is its unique minimum point. It is weakly
lower semicontinuous by \ref{AA2} and coercive on $Y$ by
Lemma~\ref{lem:assumptions}(b) and \eqref{eq:X-norm-bound}, hence it has a
minimum point $w_\lambda(z)$. Since $J_\lambda'(0)=0$, $w_\lambda(0)=0$.

Let $z_n\to z$. By minimality and \ref{BB1}, $(w_\lambda(z_n))$ is bounded.
If $w_\lambda(z_n)\weak y$ along a subsequence, then by \ref{AA2} and
minimality
\begin{align*}
 I_\lambda(z+y)&\le\liminf_{n\to\infty}I_\lambda(z_n+w_\lambda(z_n))
 \le\limsup_{n\to\infty}I_\lambda(z_n+w_\lambda(z_n))\\
 &\le\lim_{n\to\infty}I_\lambda(z_n+w_\lambda(z))=I_\lambda(z+w_\lambda(z)).
\end{align*}
Hence $y=w_\lambda(z)$, $I_\lambda(z_n+w_\lambda(z_n))\to I_\lambda(z+w_\lambda(z))$,
and \ref{AA3} gives $w_\lambda(z_n)\to w_\lambda(z)$. Finally, by maximality,
\[
 J_\lambda(z+\zeta+w_\lambda(z))-J_\lambda(z+w_\lambda(z))
 \le j_\lambda(z+\zeta)-j_\lambda(z)
 \le J_\lambda(z+\zeta+w_\lambda(z+\zeta))-J_\lambda(z+w_\lambda(z+\zeta)).
\]
By the mean value theorem and the continuity of $J_\lambda'$ and
$w_\lambda$, both bounds equal
$J_\lambda'(z+w_\lambda(z))\zeta+o(\|\zeta\|_Z)$ as $\zeta\to0$.
\end{proof}

Let $P_Z\colon X\to Z$ be the projection along $Y$. We put
\begin{equation}\label{eq:larger}
 \M_\lambda=\left\{u\in X\setminus Y:\ J_\lambda'(u)|_Y=0,\ J_\lambda'(u)u\le0\right\}
 \supset\N_\lambda .
\end{equation}
By Lemma~\ref{lem:reduction} and \eqref{eq:Jderivative}, every
$u=z+y\in\M_\lambda$ satisfies
\begin{equation}\label{eq:radial-constraint}
 y=w_\lambda(z),\qquad Q(v^+)+\lambda\GG(u)\le\PP(u)+b(y).
\end{equation}

\begin{lemma}\label{lem:small-reduction}
Let $0\le\lambda_n\le\bar\lambda$ and $z_n\in Z\setminus\{0\}$ with
$t_n=\|z_n\|_Z\to0$. Put $y_n=w_{\lambda_n}(z_n)$ and
$D_n=t_n^p+\lambda_nt_n^q$. Then
\begin{equation}\label{eq:small-h}
 L_n:=b(y_n)+\|y_n\|_p^p+\lambda_n\|y_n\|_q^q=o(D_n).
\end{equation}
\end{lemma}

\begin{proof}
Since ${s^q\le s^2+s^p}$, \eqref{eq:b-bounds} gives
$L_n\le C(b(y_n)+\|y_n\|_p^p)$. By Lemma~\ref{lem:assumptions}(a) and the
minimality of $y_n$,
\begin{equation}\label{eq:L-control}
\begin{aligned}
 cL_n&\le I_{\lambda_n}(z_n+y_n)-I_{\lambda_n}(z_n)-I_{\lambda_n}'(z_n)y_n
 \le-\int_\Omega h_{\lambda_n}(x,z_n)\cdot y_n\dx\\
 &\le C\int_\Omega\left(|z_n|^{p-1}+\lambda_n|z_n|^{q-1}\right)|y_n|\dx .
\end{aligned}
\end{equation}
The H\"older and Young inequalities and $Z\hookrightarrow L^p$ give
$L_n\le CD_n$. Let $e_n=z_n/t_n$,
\[
 U_n=D_n^{-1/p}|y_n|,\qquad W_n=\lambda_n^{1/q}D_n^{-1/q}|y_n| .
\]
Then $(U_n)$ is bounded in $L^p$, $(W_n)$ is bounded in $L^q$ and, by
\eqref{eq:b-bounds},
$\|U_n\|_2+\|W_n\|_2\le C(D_n^{1/2-1/p}+D_n^{1/2-1/q})\to0$; hence
$U_n\weak0$ in $L^p$ and $W_n\weak0$ in $L^q$. Dividing \eqref{eq:L-control}
by $D_n$ and using $t_n^p\le D_n$, $\lambda_nt_n^q\le D_n$ we get
\[
 \frac{L_n}{D_n}\le C\int_\Omega\left(|e_n|^{p-1}U_n+|e_n|^{q-1}W_n\right)\dx .
\]
Since $(e_n)$ is bounded in $Z$, it is relatively compact in $L^p$ and in
$L^q$, and the right-hand side tends to $0$.
\end{proof}

For $u\in X$ and $\lambda\ge0$ we put
\begin{equation}\label{eq:R-error}
 \RR_\lambda(u)=\int_\Omega
 \frac{\left(|u|^{p-1}+\lambda|u|^{q-1}\right)^2}{1+|u|^{p-2}}\dx .
\end{equation}

\begin{lemma}\label{lem:kernel-estimates}
Let $\lambda_n\in(0,\bar\lambda]$, $\lambda_n\to0$, $u_n\in\M_{\lambda_n}$
and $\lambda_n\GG(u_n)\ge{\chi}\PP(u_n)$ for some ${\chi}>0$. Then
$\V_0\ne\{0\}$, and for a subsequence, with $t_n=\|P_Zu_n\|_Z$,
\begin{gather}
 c\lambda_n^{1/(p-q)}\le t_n\le C\lambda_n^{1/(p-q)},
 \qquad \frac{u_n}{t_n}\to {v^0}\ \text{in }L^p
 \ \text{for some }{v^0}\in\V_0,\ \|{v^0}\|_Z=1,\label{eq:kernel-scale}\\
 \limsup_{n\to\infty}\frac{\lambda_n\GG(u_n)}{\PP(u_n)}\le1,\qquad
 \lim_{n\to\infty}\frac{\RR_{\lambda_n}(u_n)}{\PP(u_n)}=0 .
 \label{eq:kernel-limits}
\end{gather}
The constants in \eqref{eq:kernel-scale} depend also on ${\chi}$.
\end{lemma}

\begin{proof}
Write $u_n=z_n+y_n$, $z_n=v_n^++{v_n^0}$. By \ref{R1}, \ref{R3} and H\"older's
inequality,
\[
 a_0\|u_n\|_p^p\le\PP(u_n)\le\frac{\lambda_n}{{\chi}}\GG(u_n)
 \le C\lambda_n\|u_n\|_p^q,
\]
so $\|u_n\|_p\le C\lambda_n^{1/(p-q)}$. By \eqref{eq:radial-constraint}
and \eqref{eq:b-bounds},
$t_n^2=Q(v_n^+)+({v_n^0},{v_n^0})_V\le\PP(u_n)+C\|u_n\|_2^2\le C\lambda_n^{2/(p-q)}$.
Let $e_n=z_n/t_n$ and $D_n=t_n^p+\lambda_nt_n^q$. By
Lemma~\ref{lem:small-reduction} and \ref{R1},
$\PP(u_n)\le Ct_n^p+o(D_n)$ and
\[
 \lambda_n|\GG(u_n)-\GG(z_n)|\le
 C\left((\lambda_n\|z_n\|_q^q)^{1-1/q}(\lambda_n\|y_n\|_q^q)^{1/q}
 +\lambda_n\|y_n\|_q^q\right)=o(D_n).
\]
Inserting this into \eqref{eq:radial-constraint} we get
\begin{equation}\label{eq:radial-expanded}
 0\le Q(v_n^+)+\lambda_nt_n^q\GG(e_n)\le Ct_n^p+o(D_n).
\end{equation}
Since $D_n=o(t_n^2)$, $Q(v_n^+/t_n)\to0$, i.e.\ the component of $e_n$ in
$\V^+$ tends to $0$. As $\|e_n\|_Z=1$ and $\V_0$ is finite-dimensional, we
conclude that $\V_0\ne\{0\}$ and, for a subsequence, $e_n\to {v^0}$ in $Z$ with
${v^0}\in\V_0$, $\|{v^0}\|_Z=1$; in particular $\GG(e_n)\to\GG({v^0})>0$. Then
\eqref{eq:radial-expanded} gives $\lambda_nt_n^q\le Ct_n^p$, which is the
lower bound in \eqref{eq:kernel-scale}, and $D_n\le Ct_n^p$. Now
\eqref{eq:small-h} yields $\|y_n\|_p^p+b(y_n)=o(t_n^p)$, so
$u_n/t_n=e_n+y_n/t_n\to {v^0}$ in $L^p$ and $\PP(u_n)\ge a_0\|u_n\|_p^p\ge ct_n^p$.
The first relation in \eqref{eq:kernel-limits} follows from
\eqref{eq:radial-constraint}, since
$\lambda_n\GG(u_n)\le\PP(u_n)+b(y_n)=\PP(u_n)+o(t_n^p)$.

Let ${\bar u_n}=u_n/t_n$ and $\varrho_n=t_n|{\bar u_n}|$. Using
$\lambda_n\le Ct_n^{p-q}$ we estimate the integrand of
$t_n^{-p}\RR_{\lambda_n}(u_n)$ by
\[
 C|{\bar u_n}|^p\frac{\varrho_n^{p-2}}{1+\varrho_n^{p-2}}
 +C\,\frac{t_n^{p-2}|{\bar u_n}|^{2q-2}}{1+\varrho_n^{p-2}} .
\]
The first term is bounded by $C|{\bar u_n}|^p$. The second is bounded both by
$C|{\bar u_n}|^{2q-2}$ and by $C|{\bar u_n}|^{2q-p}$; if $2q\le p$ we use the first bound
and $2q-2<p$, otherwise the second one and $0<2q-p<p$, so in both cases it
is bounded by $C(1+|{\bar u_n}|^p)$. Both terms tend to $0$ a.e.\ along a subsequence
because $t_n\to0$ and ${\bar u_n}\to {v^0}$ a.e. As ${\bar u_n}\to {v^0}$ in $L^p$, Vitali's
theorem gives $t_n^{-p}\RR_{\lambda_n}(u_n)\to0$, and the second relation in
\eqref{eq:kernel-limits} follows from $\PP(u_n)\ge ct_n^p$.
\end{proof}

For $u\in X$, $\eta\in Y$ and $t\ge0$ let
\begin{equation}\label{eq:defect}
 \Delta_\lambda(u;t,\eta)=J_\lambda(u)-J_\lambda(tu+\eta)
 +J_\lambda'(u)\left[\frac{t^2-1}{2}u+t\eta\right].
\end{equation}
Since $Q(\eta)=-b(\eta)$ for $\eta\in Y$, expanding the quadratic part we
obtain
\begin{equation}\label{eq:cone-exact}
 \Delta_\lambda(u;t,\eta)=\frac12b(\eta)
 +\int_\Omega\mathcal D_\lambda(x,u;t,\eta)\dx .
\end{equation}

\begin{proposition}\label{prop:local-cones}
There are $\lambda_0\in(0,\bar\lambda]$, $c_*>0$ and $\varepsilon_0\in(0,\frac12)$
such that for $0\le\lambda<\lambda_0$ and $u\in\M_\lambda$
\begin{align}
 J_\lambda(u)-\tfrac12J_\lambda'(u)u&\ge c_*\PP(u),\label{eq:positive-energy}\\
 \Delta_\lambda(u;t,\eta)&\ge c_*\left(b(\eta)+(t-1)^2\PP(u)\right)
 \quad\text{for }\eta\in Y,\ |t-1|<\varepsilon_0 .\label{eq:strict-local}
\end{align}
\end{proposition}

\begin{proof}
Let $0\le\lambda\le\bar\lambda$, $u\in X$, $\eta\in Y$
and $t\in[\frac12,\frac32]$. By \eqref{eq:cone-exact},
Lemma~\ref{lem:pointwise}(i) and \eqref{eq:b-bounds} (recall
$C\bar\lambda^\sigma\le\delta/4$),
\begin{equation}\label{eq:cone-rough}
 \Delta_\lambda(u;t,\eta)\ge c_1b(\eta)
 +(t-1)^2\left(c_1\PP(u)-C_1\lambda\GG(u)\right).
\end{equation}
Moreover, for every $\varepsilon'>0$,
\[
 |t-1|\left(|u|^{p-1}+\lambda|u|^{q-1}\right)|\eta|
 \le\varepsilon'\left(1+|u|^{p-2}\right)|\eta|^2
 +\frac{(t-1)^2}{4\varepsilon'}\,
 \frac{(|u|^{p-1}+\lambda|u|^{q-1})^2}{1+|u|^{p-2}} .
\]
Using this with $\varepsilon'$ small in Lemma~\ref{lem:pointwise}(ii) and
\eqref{eq:b-bounds}, we get from \eqref{eq:cone-exact}
\begin{equation}\label{eq:cone-sharp}
 \Delta_\lambda(u;t,\eta)\ge c_2b(\eta)+\varphi_\gamma(t)\PP(u)
 -\lambda\varphi_q(t)\GG(u)-C_2(t-1)^2\RR_\lambda(u).
\end{equation}
The constants $c_1,C_1,c_2,C_2>0$ do not depend on $\lambda$, $u$, $\eta$
and $t$.

We now fix the remaining constants. First, let $\chi_1=c_1/(2C_1)$. Since
$\gamma>q$, we may fix $\bar\varepsilon>0$ with
$(1+\bar\varepsilon)(q-2)<\gamma-2$. By Lemma~\ref{lem:Ds}(a),
$\left(\varphi_\gamma(t)-(1+\bar\varepsilon)\varphi_q(t)\right)/(t-1)^2\to
\frac12\left(\gamma-2-(1+\bar\varepsilon)(q-2)\right)>0$ as $t\to1$, hence
there are $\varepsilon_0\in(0,\frac12)$ and $d_0>0$ such that
\begin{equation}\label{eq:phi-gap}
 \varphi_\gamma(t)-(1+\varepsilon)\varphi_q(t)\ge d_0(t-1)^2
 \qquad\text{for }|t-1|<\varepsilon_0,\ 0<\varepsilon\le\bar\varepsilon;
\end{equation}
for $\varepsilon<\bar\varepsilon$ this follows from the case
$\varepsilon=\bar\varepsilon$, because $\varphi_q\ge0$. Next, we choose
$\varepsilon\in(0,\bar\varepsilon]$ so small that
$\varepsilon(\frac12-\frac1q)\le\frac12(\frac1q-\frac1\theta)$ and
$C_2\varepsilon\le d_0/2$. Finally, Lemma~\ref{lem:kernel-estimates} and an
argument by contradiction show that there is $\lambda_\varepsilon>0$ such
that for $0\le\lambda<\lambda_\varepsilon$ and $u\in\M_\lambda$
\begin{equation}\label{eq:ratio-all}
 \lambda\GG(u)\le(1+\varepsilon)\PP(u),\qquad\text{and}\qquad
 \RR_\lambda(u)\le\varepsilon\PP(u)\ \text{ if }\ \lambda\GG(u)\ge\chi_1\PP(u);
\end{equation}
for $\lambda=0$ both statements are trivial. We put
\[
 \lambda_0=\min\{\bar\lambda,\lambda_\varepsilon\},\qquad
 c_*=\min\left\{\frac12\left(\frac1q-\frac1\theta\right),\frac{c_1}2,c_2,\frac{d_0}2\right\}.
\]

Let $0\le\lambda<\lambda_0$ and $u\in\M_\lambda$. By
\eqref{eq:primitive-bounds},
\begin{align*}
 J_\lambda(u)-\tfrac12J_\lambda'(u)u
 &=\int_\Omega\left(\tfrac12f(x,|u|)|u|-F(x,|u|)\right)\dx
 -\left(\frac12-\frac1q\right)\lambda\GG(u)\\
 &\ge\left(\frac12-\frac1\theta\right)\PP(u)-\left(\frac12-\frac1q\right)\lambda\GG(u),
\end{align*}
and \eqref{eq:ratio-all} together with the choice of $\varepsilon$ gives
\eqref{eq:positive-energy}.

To prove \eqref{eq:strict-local}, let $\eta\in Y$ and $|t-1|<\varepsilon_0$;
in particular $t\in[\frac12,\frac32]$. If $\lambda\GG(u)\le\chi_1\PP(u)$,
then $c_1\PP(u)-C_1\lambda\GG(u)\ge\frac{c_1}2\PP(u)$, and
\eqref{eq:cone-rough} gives \eqref{eq:strict-local}. If
$\lambda\GG(u)>\chi_1\PP(u)$, then by \eqref{eq:ratio-all}, $\varphi_q\ge0$
and \eqref{eq:phi-gap},
\[
 \varphi_\gamma(t)\PP(u)-\lambda\varphi_q(t)\GG(u)
 \ge\left(\varphi_\gamma(t)-(1+\varepsilon)\varphi_q(t)\right)\PP(u)
 \ge d_0(t-1)^2\PP(u)
\]
and $C_2(t-1)^2\RR_\lambda(u)\le C_2\varepsilon(t-1)^2\PP(u)\le
\frac{d_0}2(t-1)^2\PP(u)$. Hence \eqref{eq:cone-sharp} yields
\[
 \Delta_\lambda(u;t,\eta)\ge c_2b(\eta)+\frac{d_0}2(t-1)^2\PP(u),
\]
which is \eqref{eq:strict-local}.
\end{proof}

\begin{lemma}\label{lem:global}
Let $L\in C^1(X,\R)$. Suppose that for every $z\in Z$ the functional
$L(z+\cdot)$ has exactly one critical point $w(z)\in Y$, which is its
global maximum point, and that $\ell(z)=L(z+w(z))$ is of class $C^1$ with
$\ell'(z)\zeta=L'(z+w(z))\zeta$ for $\zeta\in Z$. Assume that for every
$e\in Z\setminus\{0\}$
\[
 \ell(0)=0,\qquad \ell(te)>0\ \text{for small }t>0,\qquad
 \ell(te)\to-\infty\ \text{as }t\to\infty,
\]
and that for every $u\in X\setminus Y$ with $L'(u)u=0$ and $L'(u)|_Y=0$
there is $\varepsilon_u>0$ such that $L(su+\eta)<L(u)$ for all $\eta\in Y$
and $0<|s-1|<\varepsilon_u$. Then every such $u$ satisfies
\[
 L(tu+\eta)<L(u)\qquad\text{for all }t\ge0,\ \eta\in Y\text{ with }tu+\eta\ne u .
\]
\end{lemma}

\begin{proof}
Fix $e\in Z\setminus\{0\}$ and let $\phi(t)=\ell(te)$, $t\ge0$. If
$\phi'(t_0)=0$ for some $t_0>0$, then $u=t_0e+w(t_0e)\notin Y$ satisfies
$L'(u)|_Y=0$ and $L'(u)u=t_0\phi'(t_0)=0$. Since
\[
 te+w(te)=\frac{t}{t_0}u+\left(w(te)-\frac t{t_0}w(t_0e)\right),
\]
the assumption gives $\phi(t)<\phi(t_0)$ for $0<|t-t_0|<t_0\varepsilon_u$,
i.e.\ every critical point of $\phi$ in $(0,\infty)$ is a strict local
maximum point. If there were two such points $t_1<t_2$, then $\phi$ would
attain its minimum over $[t_1,t_2]$ at some $t_m\in(t_1,t_2)$; then
$\phi'(t_m)=0$, and $t_m$ could not be a strict local maximum point. Since $\phi(0)=0$, $\phi>0$ near $0$ and
$\phi(t)\to-\infty$, $\phi$ has exactly one critical point $t_e>0$, and
$\phi$ is strictly increasing on $[0,t_e]$ and strictly decreasing on
$[t_e,\infty)$.

Now let $u=z_0+y_0\notin Y$ satisfy $L'(u)u=0$ and $L'(u)|_Y=0$. Then
$y_0=w(z_0)$, and $\phi(t)=\ell(tz_0)$ satisfies $\phi'(1)=L'(u)z_0=L'(u)u=0$,
so $t_{z_0}=1$. For $t\ge0$ and $\eta\in Y$,
$L(tu+\eta)\le\ell(tz_0)\le\ell(z_0)=L(u)$. If equality holds, then $t=1$,
and $u+\eta$ is a maximum point of $L(z_0+\cdot)$ on $z_0+Y$, so $\eta=0$.
\end{proof}

\begin{proof}[Proof of Theorem~\textup{\ref{thm:ground-state}}]
Let $\lambda_0$ be given by Proposition~\ref{prop:local-cones} and
$0<\lambda<\lambda_0$.

 Since $\N_\lambda\subset\M_\lambda$,
\eqref{eq:positive-energy} gives $J_\lambda(u)\ge c_*\PP(u)>0$ for
$u\in\N_\lambda$, so $\N_\lambda$ coincides with the set $\N$ in
\eqref{eq:N}. If $u\ne0$ is a critical point of $J_\lambda$, then $u\notin Y$,
because $0$ is the only critical point of $J_\lambda|_Y$
(Lemma~\ref{lem:reduction}); hence $u\in\N_\lambda$ and $J_\lambda(u)>0$.

By Lemma~\ref{lem:assumptions},
$J_\lambda$ satisfies \ref{AA1}--\ref{AA4}, \ref{BB1} and \ref{BB2}. To
verify \ref{BB3}, we apply
Lemma~\ref{lem:global} with $L=J_\lambda$, $w=w_\lambda$ and $\ell=j_\lambda$.
The regularity assumptions hold by Lemma~\ref{lem:reduction}. For
$e\in Z\setminus\{0\}$ we have $j_\lambda(te)\ge J_\lambda(te)>0$ for small
$t>0$ by Lemma~\ref{lem:assumptions}(d), and
\[
 \frac{j_\lambda(te)}{t^2}=\frac12\|e\|_Z^2
 -\frac{I_\lambda\left(t(e+t^{-1}w_\lambda(te))\right)}{t^2}\to-\infty
 \qquad(t\to\infty)
\]
by \ref{BB2}. If $u\notin Y$, $J_\lambda'(u)u=0$ and $J_\lambda'(u)|_Y=0$,
then $u\in\M_\lambda$, the last term in \eqref{eq:defect} vanishes, and
\eqref{eq:strict-local} gives
\[
 J_\lambda(u)-J_\lambda(tu+\eta)\ge c_*\left(b(\eta)+(t-1)^2\PP(u)\right)>0
\]
for $\eta\in Y$ and $0<|t-1|<\varepsilon_0$. By Lemma~\ref{lem:global},
\eqref{eq:cone-J} and hence \ref{BB3} hold.

 For $u\in\M_\lambda$, \eqref{eq:Jderivative}
gives $Q(u)\le\PP(u)-\lambda\GG(u)\le\PP(u)$, hence
\begin{equation}\label{eq:coercive-app}
 {\mathfrak a}(u,u)=Q(u)+(u,u)_V\le\PP(u)+C\|u\|_p^2,
\end{equation}
and $\|u\|_X^2\le C(\PP(u)+\PP(u)^{2/p})$. Since $J_\lambda\ge c_*\PP$ on
$\N_\lambda$, $J_\lambda$ is coercive on $\N_\lambda$.

 Let $(u_n)\subset\N_\lambda$, $J_\lambda(u_n)\to c$ and
$J_\lambda'(u_n)\to0$. Then $(u_n)$ is bounded. Write $u_n=v_n+w_n$ with
$v_n\in\V$, $w_n\in\W$. For a subsequence $v_n\weak v$ in $\V$ and, by
\ref{L2}, $v_n\to v$ in $L^p$ and in $L^2$. The sequence $h_\lambda(x,u_n)$
is bounded in $L^{p/(p-1)}$, and ${\mathfrak a}(u_n,\cdot)={\mathfrak a}(v_n,\cdot)$, hence
\[
 o(1)=J_\lambda'(u_n)(v_n-v)={\mathfrak a}(v_n-v,v_n-v)+o(1).
\]
Thus $v_n\to v$ in $\V$ and $z_n=P_Zu_n=P_Zv_n\to z=P_Zv$ in $Z$. Since
$u_n=z_n+w_\lambda(z_n)$ by \eqref{eq:radial-constraint},
Lemma~\ref{lem:reduction} gives $u_n\to z+w_\lambda(z)$ in $X$. Hence
$J_\lambda$ satisfies $(PS)_c^{\T}$ in $\N_\lambda$ for every $c$.

Consequently, Theorem~\ref{thm:abstract}(d) gives a critical point
$u_\lambda\in\N_\lambda$ with $J_\lambda(u_\lambda)=\inf_{\N_\lambda}J_\lambda>0$.
Since every nonzero critical point lies in $\N_\lambda$, $u_\lambda$ is a
ground state. The minimax formula in \eqref{eq:main-level} is
Theorem~\ref{thm:abstract}(b), because $\widehat X(z/\|z\|_Z)=\{tz+y:t\ge0,\ y\in Y\}$.
Finally, $J_\lambda$ is even, because $Q$ is quadratic and $H_\lambda(x,|u|)$
depends only on $|u|$, and $(PS)_d^{\T}$ holds in $\N_\lambda$ for every $d$.
Since $\dim Z=\infty$, Theorem~\ref{thm:abstract}(e) gives the sequence $(u_k)$.
\end{proof}

\begin{remark}\label{rem:beta}
In Theorem~\ref{thm:ground-state}, \ref{R3} may be replaced by
\begin{equation}\label{eq:kernel-beta}
 0\le\beta\in L^\infty(\Omega),\qquad
 \int_\Omega\beta(x)|{v^0}|^q\dx>0\quad\text{for every }{v^0}\in\V_0\setminus\{0\}.
\end{equation}
The lower bound $\beta\ge\beta_0$ was used only to obtain
$\GG({v^0})\ge c\|{v^0}\|_Z^q$ on $\V_0$ in Lemma~\ref{lem:assumptions}(d) and
$\GG({v^0})>0$ in Lemma~\ref{lem:kernel-estimates}, and both follow from
\eqref{eq:kernel-beta} since $\V_0$ is finite-dimensional. If $\V_0=\{0\}$,
it suffices that $0\le\beta\in L^\infty(\Omega)$.
\end{remark}

\begin{remark}\label{rem:renorming}
By \eqref{eq:primitive-bounds} and \eqref{eq:absorb-q},
$H_\lambda(x,s)\ge\frac{a_0}{2p}s^p-\varepsilon_\lambda s^2$ with
$\varepsilon_\lambda=C\lambda^{(p-2)/(p-q)}$. Since
$\|u\|_2^2\le C_0(\|z\|_Z^2+b(y))$, \eqref{eq:resonant-I} gives
$I_\lambda(u)\ge-C_0\varepsilon_\lambda\|z\|_Z^2$ whenever
$C_0\varepsilon_\lambda\le\frac12$. By Proposition~\ref{prop:renorming}(a),
for small $\lambda>0$ the functional $J_\lambda$ satisfies the assumptions of
\cite[Theorem 4.2(a),(b)]{BaM} with $\|z\|_Z^2$ replaced by
$(1+2C_0\varepsilon_\lambda)\|z\|_Z^2$, so Theorem~\ref{thm:ground-state} can
also be obtained from \cite[Theorem 4.2]{BaM}. The change of norm leaves
$J_\lambda$ and $\N_\lambda$ unchanged; the cone condition \ref{BB3} still
has to be verified as above.
\end{remark}

\section{The quasilinear problem}\label{sec:magnetic}

\begin{proof}[Proof of Proposition~\textup{\ref{prop:diameter}}]
Let $d=\diam\Omega$ and $v\in\V\setminus\{0\}$. Let $\varphi\in H_0^1(\Omega)$
be the solution of
\[
 \int_\Omega\nabla\varphi\cdot\nabla{\vartheta}\dx=\int_\Omega v\cdot\nabla{\vartheta}\dx
 \qquad\text{for all }{\vartheta}\in H_0^1(\Omega),
\]
and ${\bar v}=v-\nabla\varphi$. Since $\nabla H_0^1(\Omega)\subset H_0(\mathrm{curl};\Omega)$,
we have ${\bar v}\in H_0(\mathrm{curl};\Omega)$, $\dv {\bar v}=0$ and $\curl {\bar v}=\curl v$.
The gradients of functions in $C_c^\infty(\Omega)$ are curl-free test fields
in the definition of $\V$, and they are dense in $\nabla H_0^1(\Omega)$;
hence $(v,\nabla\varphi)_V=0$ and
\[
 (v,v)_V=({\bar v},{\bar v})_V-(\nabla\varphi,\nabla\varphi)_V\le\|V\|_{L^\infty}\|{\bar v}\|_2^2 .
\]
For convex $\Omega$, Pauly's estimate \cite[Theorem 5]{Pauly} together with
the Payne--Weinberger inequality \cite{PW,Bebendorf} gives
$\|{\bar v}\|_2\le\frac d\pi\|\curl {\bar v}\|_2$ for ${\bar v}\in H_0(\mathrm{curl};\Omega)$
with $\dv {\bar v}=0$. Since ${\mu(x)^{-1}}\ge\|\mu\|_{L^\infty}^{-1}\mathrm{Id}$,
\[
 (v,v)_V\le\frac{d^2}{\pi^2}\|V\|_{L^\infty}\|\curl v\|_2^2
 \le\frac{d^2}{\pi^2}\|V\|_{L^\infty}\|\mu\|_{L^\infty}\,{\mathfrak a}(v,v),
\]
and \eqref{eq:diameter-bound} follows from \eqref{eq:first}.
\end{proof}

\begin{proof}[Proof of Theorem~\textup{\ref{thm:magnetic}}]
We assume \eqref{eq:first}, so that $Z=\V$, $Y=\W$ and $b(w)=(w,w)_V$. Let
$\bar\lambda$ and $\lambda_0$ be as in Lemma~\ref{lem:assumptions} and
Proposition~\ref{prop:local-cones}; they do not depend on $\tau$ and $r$.
Let $0\le\lambda<\lambda_0$, $\tau>0$, $r\in(1,2)$, and write
$R(u)=\|\curl u\|_r^r$. Since $\Omega$ is bounded and $r<2$, the map
$u\mapsto R(u)$ is of class $C^1$ on $X$ and
$R'(u){\psi}=r\int_\Omega|\curl u|^{r-2}\curl u\cdot\curl {\psi}\dx$; hence
$\JJ_{\lambda,\tau}\in C^1(X,\R)$ and its critical points are the weak
solutions of \eqref{eq:magnetic}. For $u=z+w$, $z\in\V$, $w\in\W$, we have
$R(u)=R(z)\le C\|z\|_Z^r$ and $R'(u)|_\W=0$, so
\begin{equation}\label{eq:magnetic-vertical}
 \JJ_{\lambda,\tau}'(u)|_\W=J_\lambda'(u)|_\W,\qquad
 \max_{w\in\W}\JJ_{\lambda,\tau}(z+w)=j_\lambda(z)+\frac\tau rR(z),
\end{equation}
and the unique maximum point of $\JJ_{\lambda,\tau}$ on $z+\W$ is
$z+w_\lambda(z)$.

 We equip $Z$ with the norm $\sqrt2\|\cdot\|_Z$ and write
\[
 \JJ_{\lambda,\tau}(u)=\|z\|_Z^2-\II(u),\qquad
 \II(u)=I_\lambda(u)+\frac12\|z\|_Z^2-\frac\tau rR(z).
\]
The two additional terms are continuous functions of $z$ and vanish on
$\W$. Hence \ref{AA1}--\ref{AA3} for $\II$ follow from
Lemma~\ref{lem:assumptions}(c). By Lemma~\ref{lem:assumptions}(b) and $r<2$,
\[
 \II(u)\ge\frac14\|z\|_Z^2+\frac12b(w)+c\|u\|_p^p-C_{\tau,r},
\]
which together with \eqref{eq:X-norm-bound} gives \ref{BB1}; \ref{BB2}
follows from Lemma~\ref{lem:assumptions}(c), since
\[
 t_n^{-2}R(t_nz_n)\le Ct_n^{r-2}\|z_n\|_Z^r\to0 .
\]

To verify \ref{AA4}, let $z=v+{v^0}$ with $v\in\V^+$, ${v^0}\in\V_0$. Since
${v^0}\mapsto\|\curl {v^0}\|_r$ is a norm on the finite-dimensional space $\V_0$,
\[
 \|{v^0}\|_Z\le C\|\curl {v^0}\|_r\le C\left(R(z)^{1/r}+\|\curl v\|_r\right)
 \le C\left(R(z)^{1/r}+\|v\|_Z\right).
\]
If $\|z\|_Z$ is so small that $R(z)\le1$, then $R(z)^{2/r}\le R(z)$ and
$\|z\|_Z^2\le C(\|v\|_Z^2+R(z))$. By \eqref{eq:primitive-bounds},
\[
 \JJ_{\lambda,\tau}(z)\ge\frac12\|v\|_Z^2+\frac\tau rR(z)-C\|z\|_Z^p
 \ge c_{\tau,r}\|z\|_Z^2-C\|z\|_Z^p .
\]
This gives \ref{AA4}, and $\JJ_{\lambda,\tau}(z)>0$ for small
$\|z\|_Z>0$, also for $\lambda=0$ and $\xi_1=1$.

 If $u\in\N_{\lambda,\tau}$, then by
\eqref{eq:magnetic-vertical} and the $r$-homogeneity of $R$,
\begin{equation}\label{eq:inclusion}
 J_\lambda'(u)u=-\tau R(u)\le0,\qquad J_\lambda'(u)|_\W=0,
\end{equation}
so $\N_{\lambda,\tau}\subset\M_\lambda$, and \eqref{eq:positive-energy} gives
\begin{equation}\label{eq:positive-perturbed}
 \JJ_{\lambda,\tau}(u)=J_\lambda(u)-\tfrac12J_\lambda'(u)u
 +\tau\left(\frac1r-\frac12\right)R(u)
 \ge c_*\PP(u)+\tau\left(\frac1r-\frac12\right)R(u)>0 .
\end{equation}
Hence $\N_{\lambda,\tau}$ coincides with the set $\N$ in \eqref{eq:N}, and,
by \eqref{eq:coercive-app}, $\JJ_{\lambda,\tau}$ is coercive on
$\N_{\lambda,\tau}$. A critical point $u\ne0$ of $\JJ_{\lambda,\tau}$ does
not lie in $\W$, since $\JJ_{\lambda,\tau}|_\W=J_\lambda|_\W$ has the only
critical point $0$; thus $u\in\N_{\lambda,\tau}$ and
$\JJ_{\lambda,\tau}(u)>0$.

Concerning \ref{BB3}, for $t\ge0$ and $w\in\W$ we have
$R(tu+w)=t^rR(u)$. By \eqref{eq:defect} and \eqref{eq:inclusion}, for
$u\in\N_{\lambda,\tau}$,
\begin{equation}\label{eq:cone-perturbed}
 \JJ_{\lambda,\tau}(u)-\JJ_{\lambda,\tau}(tu+w)
 =\Delta_\lambda(u;t,w)
 +\tau\left(\frac{t^2-1}{2}-\frac{t^r-1}{r}\right)R(u),
\end{equation}
and the bracket is nonnegative since $\varphi_r\le0$ for $r<2$ (by the
concavity of $s\mapsto s^{r/2}$). Thus \eqref{eq:strict-local} gives
$\JJ_{\lambda,\tau}(tu+w)<\JJ_{\lambda,\tau}(u)$ for $w\in\W$ and
$0<|t-1|<\varepsilon_0$. By \eqref{eq:magnetic-vertical} and
Lemma~\ref{lem:reduction}, the function
$\ell(z)=j_\lambda(z)+\frac\tau rR(z)$ is of class $C^1$ with
$\ell'(z)\zeta=\JJ_{\lambda,\tau}'(z+w_\lambda(z))\zeta$; moreover
$\ell(te)\ge\JJ_{\lambda,\tau}(te)>0$ for small $t>0$ and
$\ell(te)\to-\infty$ as $t\to\infty$ by \ref{BB2}. Lemma~\ref{lem:global}
gives \eqref{eq:cone-J}, i.e.\ \ref{BB3}.

 Let $(u_n)\subset\N_{\lambda,\tau}$ with
$\JJ_{\lambda,\tau}(u_n)\to c$ and $\JJ_{\lambda,\tau}'(u_n)\to0$. By
\eqref{eq:positive-perturbed} and \eqref{eq:coercive-app}, $(u_n)$ is
bounded. For a subsequence, $z_n=P_Zu_n\weak z$ in $\V$ and $z_n\to z$ in
$L^p$ and $L^2$. Testing with $z_n-z$ as in the proof of
Theorem~\ref{thm:ground-state} and using $R'(u_n)=R'(z_n)$,
$R'(z)(z_n-z)\to0$, we obtain
\[
 {\mathfrak a}(z_n-z,z_n-z)+\frac\tau r\left(R'(z_n)-R'(z)\right)(z_n-z)=o(1).
\]
The second term is nonnegative by the convexity of $R$. Hence $z_n\to z$
in $\V$ and $u_n=z_n+w_\lambda(z_n)\to z+w_\lambda(z)$ in $X$.

Theorem~\ref{thm:abstract}(d) now gives \eqref{eq:magnetic-level}, and, as in
the proof of Theorem~\ref{thm:ground-state}, the minimizer is a ground
state. Since $R(-u)=R(u)$, the functional $\JJ_{\lambda,\tau}$ is even,
and the above argument gives $(PS)_d^{\T}$ in $\N_{\lambda,\tau}$ for every
$d$; since $\dim\V=\infty$, Theorem~\ref{thm:abstract}(e) yields the sequence $(u_k)$.
\end{proof}

\begin{remark}
Condition \eqref{eq:first} cannot be dropped in this approach. If
$\xi_1<1$ and $0\ne v\in\V^-\subset Y$, then $\curl v\ne0$ and
$\JJ_{\lambda,\tau}(tv)>0$ for small $t>0$ by the formula
\[
 \frac{\JJ_{\lambda,\tau}(tv)}{t^2}
 =\frac12Q(v)+\frac\tau rt^{r-2}\|\curl v\|_r^r+\frac\lambda qt^{q-2}\GG(v)
 +O(t^{p-2}),
\]
so \ref{AA1} fails for the splitting $X=Z\oplus Y$.
\end{remark}

\begin{example}\label{ex:cube}
Let $\Omega=(0,L)^3$, $\mu=\mathrm{Id}$ and $V=a\,\mathrm{Id}$ with
$L,a>0$. Then $\V=\{v\in H_0(\mathrm{curl};\Omega):\dv v=0\}$, which is
continuously embedded into $H^1(\Omega,\R^3)$ since $\Omega$ is convex
\cite[Theorem 2.17]{ABDG} (see also \cite[Lemma 3]{Pauly}). By the
Rellich--Kondrachov theorem, \ref{L2} holds for every $2<p<6$.

On $(0,\pi)^3$ the first positive eigenvalue of
$\curl\curl v=\varrho v$, $\nu\times v=0$, is $\varrho=2$, with
multiplicity three \cite[Section 6.1]{CD}; the eigenspace is spanned by
\[
 \begin{pmatrix}\sin x_2\sin x_3\\0\\0\end{pmatrix},\qquad
 \begin{pmatrix}0\\\sin x_1\sin x_3\\0\end{pmatrix},\qquad
 \begin{pmatrix}0\\0\\\sin x_1\sin x_2\end{pmatrix},
\]
which are divergence free, satisfy $\nu\times v=0$ and
$\curl\curl v=-\Delta v=2v$. By scaling,
\[
 \xi_1=\frac{2\pi^2}{aL^2},\qquad\text{so that}\qquad
 \xi_1\ge1\iff aL^2\le2\pi^2 .
\]
Since $\diam\Omega=\sqrt3L$, the sufficient condition of
Proposition~\ref{prop:diameter} reads $3aL^2\le\pi^2$.

For $L=\pi$ and $a=2$ we have $\xi_1=1$ and $\dim\V_0=3$. For
$1<r<2<q<p<6$, Theorem~\ref{thm:magnetic} gives a ground state and infinitely many solutions of
\[
 \curl\left(\curl u+\tau|\curl u|^{r-2}\curl u\right)-2u
 =|u|^{p-2}u-\lambda|u|^{q-2}u\ \text{ in }(0,\pi)^3,\qquad
 \nu\times u=0,
\]
for every $\tau>0$ and $0\le\lambda<\lambda_0$, and
Theorem~\ref{thm:ground-state} gives a ground state and infinitely many solutions of the same problem
with $\tau=0$ for $0<\lambda<\lambda_0$.
\end{example}

\section*{Acknowledgments}
Bartosz Bieganowski was partly supported by the National Science Centre, Poland (Grant No. 2022/47/D/ST1/00487).

\textbf{Competing interests.} The author has no competing interests to declare that are relevant to the content of this article.

\textbf{Data availability.} Not applicable.

\textbf{AI statement.} The author used the AI tool Anthropic Claude to assist with manuscript editing and final verification of the mathematical arguments developed by the author. The author takes full responsibility for the mathematical correctness and final content of the manuscript.

\bibliographystyle{abbrv}
\bibliography{references_maxwell}

\end{document}